\documentclass[11pt]{amsart}
\usepackage[utf8]{inputenc}
\usepackage[T1]{fontenc}
\usepackage{amsmath,amssymb,amsthm,mathtools}
\usepackage[authoryear,round]{natbib}
\usepackage{graphicx,booktabs,xcolor}
\usepackage{tikz}
\usepackage[margin=2.8cm]{geometry}
\usepackage[colorlinks=true,linkcolor=blue!50!black,citecolor=blue!50!black,urlcolor=blue!50!black]{hyperref}
\newtheorem{theorem}{Theorem}[section]
\newtheorem{proposition}[theorem]{Proposition}
\newtheorem{lemma}[theorem]{Lemma}
\newtheorem{corollary}[theorem]{Corollary}
\theoremstyle{definition}
\newtheorem{definition}[theorem]{Definition}
\theoremstyle{remark}
\newtheorem{remark}[theorem]{Remark}

\newcommand{\Pp}{\mathbb{P}}
\newcommand{\E}{\mathbb{E}}
\newcommand{\R}{\mathbb{R}}
\newcommand{\one}{\mathbf{1}}
\newcommand{\vol}{\mathrm{vol}}
\newcommand{\dir}{\mathrm{dir}}
\newcommand{\lev}{\mathrm{lev}}
\newcommand{\fb}{\mathrm{fb}}
\newcommand{\norm}[1]{\lVert#1\rVert}

\begin{document}

\title[Direction, volatility and leverage in Chatterjee's rank correlation]{Direction, volatility and leverage\\ in Chatterjee's rank correlation}

\author{Karl Friedrich Siburg}
\address{Fakult\"at f\"ur Mathematik, Technische Universit\"at Dortmund, 44227 Dortmund, Germany}
\email{karlfriedrich.siburg@tu-dortmund.de}

\date{}

\begin{abstract}
Chatterjee's rank correlation $\xi$ quantifies how well a random variable $Y$ can be predicted from $X$, but not whether this concerns the direction or the size of $Y$. Using the reflections of the unit square, we decompose $\xi$ orthogonally into four parts, which we call direction, volatility, leverage and feedback. The decomposition holds for every copula, and each part can be expressed by $\xi$-coefficients of the variables and their magnitudes. Spearman's $\rho$ and Blomqvist's $\beta$ depend only on the direction, and we determine the exact regions of the directional part together with either of them. We then study the set of all possible values of the four parts. It is compact and convex, but not a polytope, and the pair of volatility and leverage ranges exactly over a quadrilateral. If the later magnitude is a function of the present value, we determine all possible values of the four parts by solving an optimal transport problem. Finally, we consider volatility models $Y=\sigma\varepsilon$. For Gaussian $\varepsilon$ they attain the whole quadrilateral except for two of its edges, whereas for a given law of the volatility $\sigma$ the sum of the volatility and the leverage part is bounded by a constant for which we give an explicit formula.
\end{abstract}


\maketitle

\section{Introduction}

It is a fundamental problem in statistics to quantify how much information a random variable $X$ contains about another random variable $Y$. If both have continuous distribution functions and $C$ is their copula, a popular measure for this purpose is the coefficient
\begin{equation}\label{eq:xi0}
\xi(C)=6\int_0^1\!\!\int_0^1\bigl(\partial_1C(u,v)-v\bigr)^2du\,dv
\end{equation}
introduced by \citet{DetteSiburgStoimenov2013}. It vanishes if and only if $X$ and $Y$ are independent, it equals $1$ if and only if $Y$ is a function of $X$, and it is the limit of Chatterjee's rank correlation \citep{Chatterjee2021}. However, being a single number, $\xi$ only quantifies how well $Y$ can be predicted from $X$, but not which feature of $Y$ is predictable.

Recent work has related $\xi$ to other rank coefficients by determining exact regions, that is, the sets of all pairs of values which $\xi$ and the other coefficient can take. These regions are now known for Spearman's $\rho$ \citep{AnsariRockel2026}, Spearman's footrule \citep{Rockel2026footrule}, Blest's coefficient \citep{Rockel2026blest} and Blomqvist's $\beta$ \citep{OrendayLaresRockel2026}. Moreover, \citet{FuchsLimbachSchuerrer2026} determine the region of $\xi$ and Kendall's $\tau$ for lower semilinear copulas, and they show that $\xi$ never exceeds $\tau$, $\rho$ or the footrule in this class. In all these papers $\xi$ is compared, as a whole, with another coefficient. In contrast, the present article studies the internal structure of $\xi$.

Financial returns illustrate the relevance of this question. Let $X$ and $Y$ be the returns of a stock today and tomorrow. Whether $Y$ will be positive or negative is almost impossible to predict from $X$. The size of $Y$, however, is predictable to some extent, for ``large changes tend to be followed by large changes---of either sign'' \citep{Mandelbrot1963}. Moreover, a loss today is usually followed by larger fluctuations than a gain of the same size. These are three different statements about the pair $(X,Y)$ with quite different consequences for an investor, but the coefficient $\xi$ does not distinguish between them.

The starting point of this article is the observation that $\xi$ splits into separate contributions for these effects, which are determined by the symmetries of the unit square. The square has the two reflections $u\mapsto1-u$ and $v\mapsto1-v$. As every function of two variables, the difference between $C$ and the independence copula $\Pi$ splits into four parts which are even or odd in $u$ and in $v$ about $\frac12$,
\begin{equation}\label{eq:introD}
C-\Pi=D_\dir+D_\vol+D_\lev+D_\fb .
\end{equation}
The reflections act isometrically with respect to the scalar product $\langle D,E\rangle_1=\iint\partial_1D\,\partial_1E\,du\,dv$, and therefore the four parts are orthogonal. Since $\xi(C)=6\,\langle C-\Pi,C-\Pi\rangle_1$, the theorem of Pythagoras yields
\begin{equation}\label{eq:intro}
\xi=\xi_\dir+\xi_\vol+\xi_\lev+\xi_\fb .
\end{equation}
We point out that \eqref{eq:intro} is an identity which holds for every copula and does not require any model assumptions.

These four numbers have a simple interpretation. The reflection $u\mapsto1-u$ exchanges the two sides of the median of $X$ and preserves the distance from the median, measured in ranks. We call the side of the median the \emph{sign} and the distance the \emph{magnitude}. Then each of the four parts belongs to one of the four possible influences of today's sign and magnitude on tomorrow's sign and magnitude:
\begin{center}
\renewcommand{\arraystretch}{1.25}
\begin{tabular}{lcc}
\toprule
 & later sign & later magnitude\\
\midrule
present sign & $\xi_\dir$ (direction) & $\xi_\lev$ (leverage)\\
present magnitude & $\xi_\fb$ (feedback) & $\xi_\vol$ (volatility)\\
\bottomrule
\end{tabular}
\end{center}
The part $\xi_\vol$ measures volatility clustering, that is, large changes following large changes. The part $\xi_\lev$ measures what is known as the leverage effect, that is, the influence of the sign of a return on the later volatility. For the converse direction, from the volatility to the returns, the financial literature uses the term volatility feedback, see \citet{BekaertWu2000}. There it stands for a specific economic mechanism, namely that a higher expected volatility raises the required return and thereby moves the price. We borrow the name for $\xi_\fb$, which measures any influence of the present magnitude on the later sign, whatever its cause. Finally, the part $\xi_\dir$ measures the influence of the present sign on the later sign.

The decomposition clarifies which part of the dependence is captured by classical rank coefficients. Spearman's $\rho$ and Blomqvist's $\beta$ depend only on the directional part, and Blest's coefficient $\nu$ depends only on direction and feedback. In particular, all three are invariant under changes of the volatility and the leverage part. In Theorem~\ref{thm:rho} we show that the exact regions of the pairs $(\rho,\xi_\dir)$ and $(\beta,\xi_\dir)$ are given by
\[
\Lambda(|\rho|)\le\xi_\dir\le\tfrac34\qquad\text{and}\qquad\tfrac12\,|\beta|^3\le\xi_\dir\le\tfrac34 ,
\]
respectively, with an explicit function $\Lambda$ which satisfies $\Lambda(\rho)\ge\frac12\rho^2$.

The decomposition also leads to an exact region of another kind, which concerns $\xi$ alone. It is natural to ask which values the four parts can attain and, for instance, whether leverage is possible without volatility clustering. Theorem~\ref{thm:range} therefore studies the set $\mathcal R\subset\R^4$ of all possible values of the four parts. We show that
\[
\xi_\vol+\xi_\lev\le\tfrac14\qquad\text{and}\qquad\xi_\lev\le\tfrac18+\xi_\vol ,
\]
and that these inequalities describe the exact range of the pair $(\xi_\vol,\xi_\lev)$. Thus leverage is possible without volatility clustering, but only up to the value $\frac18$. Moreover, a large predictability of the sign is only possible together with predictability of the magnitude, because
\[
\xi_\dir+\xi_\fb\le\tfrac12+\xi_\vol+\xi_\lev,\qquad|\xi_\dir-\xi_\fb|\le\tfrac12+\xi_\vol-\xi_\lev .
\]
These inequalities are sharp, too, and they yield the exact range of any two of the parts. The set $\mathcal R$ is convex, but not a polytope. On the face $\xi_\vol+\xi_\lev=\frac14$ we determine it completely by solving an optimal transport problem, and for $\xi_\fb=0$ we obtain an upper bound for $\xi_\dir$ which is sharp whenever $\xi_\lev\le3\,\xi_\vol$. The remaining part of the boundary is open.

Since the extremal copulas in this theorem are rather special, it is natural to ask if similar values occur in models for financial data. The standard models are of the form $Y=\sigma\varepsilon$, where the volatility $\sigma$ depends on the past and $\varepsilon$ is an independent symmetric innovation. For them only $\xi_\vol$ and $\xi_\lev$ are present. In Theorem~\ref{thm:volmod} we show that, for any fixed law of $\varepsilon$, such models attain the whole range of the pair $(\xi_\vol,\xi_\lev)$ except for at most two edges, even if $\sigma$ depends on $X$ in the monotone way which one expects in practice. If the law of $\sigma$ is given as well, however, then the sum $\xi_\vol+\xi_\lev$ is bounded by a constant which can be much smaller than $\frac14$, and which we compute explicitly for Gaussian $\varepsilon$ (Proposition~\ref{prop:ceiling}). For instance, if $\varepsilon$ is Gaussian and the returns have a Student distribution with four degrees of freedom, then
\[
\xi_\vol+\xi_\lev\le\tfrac4\pi-\tfrac54\approx0.023 .
\]

Several authors have separated sign and magnitude in other ways. \citet{ChicheporticheBouchaud2011} expand the serial copula of a log-normal volatility model to first order into a volatility, a leverage and a linear correlation term, which lie in our volatility, leverage and direction part. \citet{McNeilNeslehovaSmith2025} study correlations of the cosine functions $\cos(j\pi U)$ and $\cos(k\pi V)$, and our four parts collect the pairs $(j,k)$ according to the parity of $j$ and $k$. The v-transforms of \citet{McNeil2021} and \citet{BladtMcNeil2022} turn returns into a volatility proxy whose copula can be modelled separately, see also \citet{HofertPang2026} and \citet{LoaizaMayaSmithManeesoonthorn2018}, and \citet{DiasHanMcNeil2027} determine the symmetries of GARCH copulas. \citet{AnatolyevGospodinov2010} decompose the return itself into sign and magnitude. Different decompositions are those of copula densities into an independence and an interaction part \citep{GenestHronNeslehova2023} and of $\xi$ into monotone parts \citep{Siburg2026}.

The article is organized as follows. Section~\ref{sec:dec} contains the decomposition, its interpretation, the relation to rank coefficients and some examples. Section~\ref{sec:range} is devoted to the exact range of the four parts, and Section~\ref{sec:volmod} to volatility models. Section~\ref{sec:concl} concludes.

\section{The decomposition}\label{sec:dec}

\subsection{Reflections and the four parts}

Let $C$ be a copula and $(U,V)\sim C$. We denote by $\Pi(u,v)=uv$ the independence copula and put
\[
D=C-\Pi .
\]
The coefficient $\xi$ in \eqref{eq:xi0} is a squared norm of $D$. More precisely, with the scalar product
\[
\langle D,E\rangle_1=\int_0^1\!\!\int_0^1\partial_1D\,\partial_1E\,du\,dv
\]
we have
\[
\xi(C)=6\,\norm{D}_1^2 .
\]
Since $\partial_1C(u,v)=\Pp(V\le v\,|\,U=u)$, this can be written as
\begin{equation}\label{eq:xi}
\xi(V|U)=6\int_0^1\E\bigl[(\Pp(V\le v\,|\,U)-v)^2\bigr]dv .
\end{equation}
We use this notation if we want to emphasize that $\xi(C)$ measures the dependence of $V$ on $U$. For any random variable $S$, not necessarily uniform, we take \eqref{eq:xi} with $S$ in place of $U$ as definition of $\xi(V|S)$.

The reflections of the unit square act on copulas. If $T_1C$ and $T_2C$ denote the copulas of $(1-U,V)$ and $(U,1-V)$, then
\[
T_1C-\Pi=S_1D,\qquad T_2C-\Pi=S_2D
\]
with the linear operators
\[
S_1D(u,v)=-D(1-u,v),\qquad S_2D(u,v)=-D(u,1-v).
\]
These are commuting involutions, and the projections $\frac14(1\pm S_1)(1\pm S_2)$ decompose $D$ into four parts.

\begin{definition}\label{def:parts}
The directional, the volatility, the leverage and the feedback part of $D=C-\Pi$ are
\begin{align}
\label{eq:Ddir}D_\dir(u,v)&=\tfrac14\bigl[D(u,v)+D(1-u,v)+D(u,1-v)+D(1-u,1-v)\bigr],\\
\label{eq:Dvol}D_\vol(u,v)&=\tfrac14\bigl[D(u,v)-D(1-u,v)-D(u,1-v)+D(1-u,1-v)\bigr],\\
\label{eq:Dlev}D_\lev(u,v)&=\tfrac14\bigl[D(u,v)+D(1-u,v)-D(u,1-v)-D(1-u,1-v)\bigr],\\
\label{eq:Dfb}D_\fb(u,v)&=\tfrac14\bigl[D(u,v)-D(1-u,v)+D(u,1-v)-D(1-u,1-v)\bigr].
\end{align}
The corresponding parts of $\xi$ are
\begin{equation}\label{eq:parts}
\xi_\dir=6\,\norm{D_\dir}_1^2,\qquad
\xi_\vol=6\,\norm{D_\vol}_1^2,\qquad
\xi_\lev=6\,\norm{D_\lev}_1^2,\qquad
\xi_\fb=6\,\norm{D_\fb}_1^2 .
\end{equation}
\end{definition}

If $C$ has a density $1+d$, then the densities of the four parts are the parts of $d$ which are even or odd about $\frac12$ in each variable. An even function of $u$ depends only on the distance of $u$ from $\frac12$, i.e.\ on the \emph{magnitude}, while an odd function changes its sign with the side of $\frac12$, i.e.\ with the \emph{sign}. More precisely, the density of $D_\dir$ is odd in both variables, that of $D_\vol$ is even in both, that of $D_\lev$ is odd in $u$ and even in $v$, and that of $D_\fb$ is even in $u$ and odd in $v$. This explains the names of the parts. Note that an odd part also contains interactions. For instance, $\xi_\lev$ collects everything about the later magnitude that depends on the present sign, including interactions of sign and magnitude.

Besides $\langle\cdot,\cdot\rangle_1$ we consider the symmetric scalar product of \citet{SiburgStoimenov2008},
\[
\langle D,E\rangle=\int_0^1\!\!\int_0^1\nabla D\cdot\nabla E\,du\,dv ,\qquad\text{for which}\qquad 3\,\norm{D}^2=\tfrac12\bigl(\xi(C)+\xi(C^\top)\bigr).
\]

\begin{theorem}[Pythagoras]\label{thm:pyth}
The decomposition
\[
C-\Pi=D_\dir+D_\vol+D_\lev+D_\fb
\]
is orthogonal with respect to $\langle\cdot,\cdot\rangle_1$ and $\langle\cdot,\cdot\rangle$. In particular,
\[
\xi(C)=\xi_\dir+\xi_\vol+\xi_\lev+\xi_\fb .
\]
\end{theorem}
\begin{proof}
We have
\[
\partial_1(S_1D)(u,v)=\partial_1D(1-u,v),\qquad\partial_1(S_2D)(u,v)=-\partial_1D(u,1-v),
\]
and similarly for $\partial_2$. Therefore, $S_1,S_2$ are commuting isometric involutions for both scalar products, hence self-adjoint, and the four operators $\frac14(1\pm S_1)(1\pm S_2)$ are orthogonal projections with sum $1$ and pairwise product $0$.
\end{proof}

\begin{remark}[Levels]\label{rem:tails}
Since $S_2$ only exchanges the levels $v$ and $1-v$, the decomposition holds for each pair $\{v,1-v\}$ separately. If we put
\[
\xi^v_\bullet=\frac1{v(1-v)}\int_0^1\bigl(\partial_1D_\bullet(u,v)\bigr)^2du,\qquad \bullet\in\{\dir,\vol,\lev,\fb\},
\]
then the sum $\xi^v$ of these four numbers lies in $[0,1]$ and measures how well the events $\{V\le v\}$ and $\{V>1-v\}$ can be predicted from $U$. The parts of $\xi$ are the averages
\[
\xi_\bullet=\int_0^1\xi_\bullet^v\;6v(1-v)\,dv .
\]
Thus $\xi$ puts most of its weight on the centre of the distribution of $V$ and little on the tails. For small $v$ the number $\xi^v$ describes the predictability of exceedances of extreme quantiles, i.e.\ of violations of the Value-at-Risk on both sides.
\end{remark}

\subsection{Interpretation by \texorpdfstring{$\xi$}{xi}-coefficients}

We now make the interpretation of the four parts precise. The magnitudes of $U$ and $V$ are
\begin{equation}\label{eq:M}
M=|2U-1|,\qquad M'=|2V-1| .
\end{equation}
Both are uniformly distributed on $(0,1)$. For $m,t\in(0,1)$, the later magnitude is described by the conditional distribution functions of $M'$ on the two sides of the median of $U$,
\begin{equation}\label{eq:G}
G_\pm(m,t)=\Pp\bigl(M'\le t\,\big|\,U=\tfrac{1\pm m}2\bigr),
\end{equation}
and the later sign by its balance beyond a given magnitude,
\begin{equation}\label{eq:H}
H_\pm(m,t)=\Pp\bigl(V>\tfrac{1+t}2\,\big|\,U=\tfrac{1\pm m}2\bigr)-\Pp\bigl(V<\tfrac{1-t}2\,\big|\,U=\tfrac{1\pm m}2\bigr).
\end{equation}
The following theorem shows that each of the four parts can be expressed by $\xi$-coefficients of the variables and their magnitudes.

\begin{theorem}\label{thm:mag}
For every copula the following holds.
\begin{enumerate}
\item[(a)] The volatility part measures the dependence of the later on the present magnitude,
\[
\xi_\vol=\tfrac14\,\xi(M'|M)=\frac32\int_0^1\!\!\int_0^1\Bigl(\frac{G_++G_-}2-t\Bigr)^2dm\,dt .
\]
\item[(b)] The leverage part measures what the present sign adds to this,
\[
\xi_\lev=\tfrac14\bigl[\xi(M'|U)-\xi(M'|M)\bigr]=\frac38\int_0^1\!\!\int_0^1(G_+-G_-)^2\,dm\,dt .
\]
\item[(c)] The feedback part measures the dependence of $V$ on the present magnitude, reduced by the volatility part,
\[
\xi_\fb=\xi(V|M)-\tfrac14\,\xi(M'|M)=\frac38\int_0^1\!\!\int_0^1(H_++H_-)^2\,dm\,dt .
\]
\item[(d)] The directional part measures what the present sign adds to the dependence of $V$ on the present magnitude, reduced by the leverage part,
\[
\xi_\dir=\bigl[\xi(V|U)-\xi(V|M)\bigr]-\tfrac14\bigl[\xi(M'|U)-\xi(M'|M)\bigr]=\frac38\int_0^1\!\!\int_0^1(H_+-H_-)^2\,dm\,dt .
\]
\end{enumerate}
In particular, $\xi_\vol+\xi_\lev=\frac14\,\xi(M'|U)\le\frac14$ and $\xi_\vol+\xi_\fb=\xi(V|M)$. Moreover, $|H_\pm|\le1-G_\pm$.
\end{theorem}
\begin{proof}
Let $F=D_\vol+D_\lev=\frac12(1+S_2)D$. Then
\[
\partial_1F(u,v)=\tfrac12\bigl(\partial_1D(u,v)-\partial_1D(u,1-v)\bigr),
\]
which is odd in $v$ about $\frac12$. For $t\in(0,1)$,
\[
\Pp(M'\le t|U=u)-t=\partial_1D\bigl(u,\tfrac{1+t}2\bigr)-\partial_1D\bigl(u,\tfrac{1-t}2\bigr)=2\,\partial_1F\bigl(u,\tfrac{1+t}2\bigr),
\]
and therefore
\[
6\,\norm{F}_1^2=12\int_0^1\!\!\int_{1/2}^1(\partial_1F)^2dv\,du=6\int_0^1\!\!\int_0^1\tfrac14\bigl(\Pp(M'\le t|U=u)-t\bigr)^2dt\,du=\tfrac14\xi(M'|U).
\]
By orthogonality the left-hand side is $\xi_\vol+\xi_\lev$. The projection $\frac12(1+S_1)$ replaces $\partial_1F(U,v)$ by its conditional expectation given $M$. Hence the same computation gives $\xi_\vol=\frac14\xi(M'|M)$. For the integral formulas in (a) and (b) note that
\[
\Pp(M'\le t|M=m)=\tfrac12(G_++G_-)(m,t),
\]
and that the difference $\Pp(M'\le t|U)-\Pp(M'\le t|M)$ equals $\pm\frac12(G_+-G_-)$ on the two halves.

Similarly, $\frac12(1+S_1)$ replaces $\partial_1D(U,v)$ by its conditional expectation given $M$, so that $\xi_\vol+\xi_\fb=\xi(V|M)$. Together with (a), (b) and Theorem~\ref{thm:pyth} this yields the first formulas in (c) and (d). For the integral formulas let $v=\frac{1-t}2$, $p=\Pp(V\le v|U)$ and $q=\Pp(V\le1-v|U)$. The part of $\partial_1D(U,\cdot)$ that is even about $\frac12$ takes at $v$ and at $1-v$ the value
\[
\tfrac12\bigl(p-v+q-(1-v)\bigr)=\tfrac12(p+q-1)=-\tfrac12H,
\]
where $H=H_\pm(M,t)$ for $U=\frac{1\pm M}2$. Its even and odd part in $u$ are
\begin{equation}\label{eq:dD}
\partial_1D_\fb=-\tfrac14(H_++H_-),\qquad\partial_1D_\dir=\mp\tfrac14(H_+-H_-).
\end{equation}
Hence $\xi_\fb=6\iint\frac1{16}(H_++H_-)^2dm\,dt$, and similarly for $\xi_\dir$. Finally, $|H_\pm|\le\Pp(M'>t\,|\,U=\frac{1\pm m}2)$.
\end{proof}

Note that each of the four parts measures only the strength of the respective effect. For instance, replacing $X$ by $-X$ reverses the leverage effect. This only changes the signs of $D_\dir$ and $D_\lev$, however, and thus all four parts of $\xi$ remain the same. Similarly, $\xi_\vol$ is also positive if large changes tend to be followed by small ones.

By Theorem~\ref{thm:mag} the normalized quantities $4\,\xi_\vol$ and $4\,\xi_\lev$ lie in $[0,1]$, which may be more natural in applications. Theorem~\ref{thm:range} will show that $4\,\xi_\lev$ even never exceeds $\frac34$.

The next result shows that direction and feedback vanish for volatility models.

\begin{proposition}[Volatility models]\label{prop:garch}
Let $Y=\sigma\varepsilon$, where $\varepsilon$ is symmetric and independent of $(X,\sigma)$ and $\sigma>0$, and let $X$ and $Y$ have continuous laws. Then
\[
\xi_\dir=\xi_\fb=0,\qquad\text{so}\qquad\xi=\xi_\vol+\xi_\lev .
\]
If moreover $X$ is symmetric and the conditional law of $\sigma$ given $X$ depends only on $|X|$, then $\xi=\xi_\vol$.
\end{proposition}
\begin{proof}
Given $X$, the variables $Y$ and $-Y$ have the same law. Therefore $T_2C=C$, i.e.\ $S_2D=D$ and $D_\dir=D_\fb=0$. In the second case $(-X,Y)$ has the same law as $(X,Y)$, so $S_1D=D$ and $D_\lev=0$ as well.
\end{proof}
Proposition~\ref{prop:garch} covers the copula of $(X_0,X_h)$ for GARCH processes with symmetric innovations and any $h\ge1$. Without asymmetry in the variance equation they are pure volatility, and an asymmetric term as in \citet{GlostenJagannathanRunkle1993} leads to an additional leverage part, but not to direction or feedback.

Leverage and feedback are related by time reversal. If $C^\top(u,v)=C(v,u)$ denotes the copula of $(V,U)$, then Definition~\ref{def:parts} yields
\[
D_\lev(C^\top)=D_\fb(C)^\top,\qquad D_\fb(C^\top)=D_\lev(C)^\top .
\]
Consequently, a symmetric copula satisfies $\xi_\lev=0$ if and only if $\xi_\fb=0$. Moreover, a volatility model as in Proposition~\ref{prop:garch} with $\xi_\lev>0$ is never time-reversible, because it satisfies $\xi_\fb=0$.

\subsection{Relation to rank coefficients}

We compare the four parts with three classical coefficients, namely Spearman's $\rho$, Blomqvist's $\beta$ and Blest's $\nu$,
\begin{equation}\label{eq:coeff}
\begin{aligned}
\rho(C)&=12\int_0^1\!\!\int_0^1(C-\Pi)\,du\,dv,\qquad\qquad \beta(C)=4\,C(\tfrac12,\tfrac12)-1,\\
\nu(C)&=24\int_0^1\!\!\int_0^1(1-u)\,C(u,v)\,du\,dv-2 .
\end{aligned}
\end{equation}

In order to state the relation, let $\Lambda:[0,1]\to[0,\frac34]$ be the increasing function whose graph is given by the point $(1,\frac34)$ and the curve
\begin{equation}\label{eq:Lambda}
\bigl(\rho,\Lambda(\rho)\bigr)=
\begin{cases}
\bigl(c-\frac9{40}c^2,\ \frac12c^2-\frac3{20}c^3\bigr),&0\le c\le1,\\[3pt]
\bigl(1-\frac1{8c^2}-\frac1{10c^3},\ \frac34-\frac1{4c}-\frac3{20c^2}\bigr),&c\ge1 .
\end{cases}
\end{equation}
For $0\le\rho\le\frac{31}{40}$ this means that
\[
\Lambda(\rho)=\tfrac2{1215}\bigl(10-\sqrt{100-90\rho}\,\bigr)^2\bigl(5+\sqrt{100-90\rho}\,\bigr)=\tfrac12\rho^2+\tfrac3{40}\rho^3+O(\rho^4).
\]

\begin{theorem}\label{thm:rho}
The coefficients $\rho$ and $\beta$ depend only on $D_\dir$, and $\nu-\rho$ depends only on $D_\fb$. Moreover, the following holds.
\begin{enumerate}
\item[(a)] The exact region of $\rho$ and $\xi_\dir$ is
\begin{equation}\label{eq:rhoregion}
\bigl\{\bigl(\rho(C),\xi_\dir(C)\bigr):C\text{ is a copula}\bigr\}=\bigl\{(\rho,d):-1\le\rho\le1,\ \Lambda(|\rho|)\le d\le\tfrac34\bigr\}.
\end{equation}
In particular, $\xi_\dir\ge\frac12\rho^2$, where the constant $\frac12$ is optimal for $\rho\to0$.
\item[(b)] The exact region of $\beta$ and $\xi_\dir$ is
\begin{equation}\label{eq:betaregion}
\bigl\{\bigl(\beta(C),\xi_\dir(C)\bigr):C\text{ is a copula}\bigr\}=\bigl\{(\beta,d):-1\le\beta\le1,\ \tfrac12|\beta|^3\le d\le\tfrac34\bigr\}.
\end{equation}
\item[(c)] For every copula, $\xi_\fb\ge\frac{15}2(\nu-\rho)^2$, where the constant $\frac{15}2$ is optimal for $\nu-\rho\to0$.
\end{enumerate}
\end{theorem}
\begin{proof}
\emph{Dependence on the parts.} $D_\dir$ is even in both variables about $\frac12$, $D_\vol$ is odd in both, $D_\lev$ is even in $u$ and odd in $v$, and $D_\fb$ is odd in $u$ and even in $v$. Hence only $D_\dir$ contributes to $\iint D$ and to $D(\frac12,\frac12)=\frac\beta4$, and only $D_\fb$ contributes to
\[
\nu-\rho=24\int_0^1\!\!\int_0^1(\tfrac12-u)\,D(u,v)\,du\,dv .
\]

\emph{Upper bound.} Let $w=\frac12(H_+-H_-)$, so that $\xi_\dir=\frac32\iint w^2dm\,dt$ by Theorem~\ref{thm:mag}. Since $|H_\pm|\le1-G_\pm$ and $\int_0^1\frac12(G_++G_-)\,dm=t$, we have
\begin{equation}\label{eq:wbound}
|w|\le1,\qquad\int_0^1|w(m,t)|\,dm\le1-t .
\end{equation}
This implies $\xi_\dir\le\frac32\int_0^1(1-t)\,dt=\frac34$. We obtain equality for every copula with $M'=M$ for which the sign of $V-\frac12$ is $s(M)$ times that of $U-\frac12$, with a measurable function $s:(0,1)\to\{-1,1\}$, because then $|w(m,t)|=1$ for $t<m$ and $w(m,t)=0$ for $t>m$. Depending on $s$, the coefficients
\[
\rho=3\int_0^1m^2s(m)\,dm\qquad\text{and}\qquad\beta=\int_0^1s(m)\,dm
\]
take all values in $[-1,1]$. If $C_0$ and $C_1$ are copulas with the same value of $\rho$ or of $\beta$, then all copulas $(1-\lambda)C_0+\lambda C_1$ share this value, and $\xi_\dir$ is continuous along this segment. Therefore, it remains to determine the minimum of $\xi_\dir$ for given $\rho$ and for given $\beta$.

\emph{Spearman's $\rho$.} As $D_\dir$ vanishes on the boundary, integration by parts and \eqref{eq:dD} give
\begin{equation}\label{eq:rhow}
\rho=12\iint D_\dir\,du\,dv=-12\iint(u-\tfrac12)\,\partial_1D_\dir\,du\,dv=3\int_0^1\!\!\int_0^1m\,w(m,t)\,dm\,dt .
\end{equation}
In particular, the Cauchy--Schwarz inequality yields $\rho^2\le9\cdot\frac13\iint w^2=2\,\xi_\dir$. We now minimize $\xi_\dir$ under the constraint \eqref{eq:wbound}. Let $c>0$ and
\[
w_c(m,t)=\min\bigl\{1,(cm-z_t)^+\bigr\},
\]
where $z_t\ge0$ is the smallest number such that $\int_0^1w_c(m,t)\,dm\le1-t$. The number $w_c(m,t)$ minimizes $\frac12w^2-cm\,w+z_t|w|$ over $w\in[-1,1]$. Since $z_t=0$ or $\int_0^1w_c\,dm=1-t$, this and \eqref{eq:wbound} imply
\[
\int_0^1\bigl(\tfrac12w^2-cm\,w\bigr)dm\ \ge\ \int_0^1\bigl(\tfrac12w_c^2-cm\,w_c\bigr)dm+z_t\int_0^1(w_c-|w|)\,dm\ \ge\ \int_0^1\bigl(\tfrac12w_c^2-cm\,w_c\bigr)dm .
\]
Integration over $t$ shows that
\begin{equation}\label{eq:support}
\xi_\dir-c\,\rho\ \ge\ d_c-c\,\rho_c,\qquad\rho_c=3\iint m\,w_c\,dm\,dt,\quad d_c=\tfrac32\iint w_c^2\,dm\,dt .
\end{equation}
Next, we construct a copula with $\rho=\rho_c$ and $\xi_\dir=d_c$. Note that $w_c$ is non-increasing in $t$, and that $z_t=0$ precisely for $t\le t_0=1-\int_0^1\min\{1,cm\}\,dm$. Let $a=w_c$ for $t\ge t_0$ and $a=w_c+(1-w_c)(1-\frac t{t_0})$ for $t<t_0$. Then $w_c\le a\le1$, $\int_0^1a(m,t)\,dm=1-t$, and $a\pm w_c$ is non-increasing in $t$ with $a(m,0)=1$. Hence
\[
\Pp\bigl(V>\tfrac{1+t}2\,\big|\,U=\tfrac{1\pm m}2\bigr)=\tfrac12(a\pm w_c)(m,t),\qquad\Pp\bigl(V<\tfrac{1-t}2\,\big|\,U=\tfrac{1\pm m}2\bigr)=\tfrac12(a\mp w_c)(m,t)
\]
defines conditional laws for which $V$ is uniformly distributed, and $H_\pm=\pm w_c$. This is the desired copula.

It remains to compute $\rho_c$ and $d_c$. Let $c\le1$. For $t\le t_0=1-\frac c2$ we have $w_c=cm$. For $t>t_0$ we write $1-t=\frac12c\,\ell^2$ with $\ell\in(0,1)$. Then $w_c=c(m-1+\ell)^+$, and
\[
\int_0^1w_c^2\,dm=\tfrac13c^2\ell^3,\qquad\int_0^1m\,w_c\,dm=c\bigl(\tfrac12\ell^2-\tfrac16\ell^3\bigr).
\]
Integrating with $dt=-c\,\ell\,d\ell$ we obtain the first line of \eqref{eq:Lambda}. The case $c\ge1$ is analogous. Here $t_0=\frac1{2c}$, and $w_c$ takes the value $1$ on an interval if $1-t>\frac1{2c}$. This gives the second line of \eqref{eq:Lambda}. As $c$ runs through $(0,\infty)$, $\rho_c$ increases from $0$ to $1$. Therefore, \eqref{eq:support} proves $\xi_\dir\ge\Lambda(\rho)$ for $0<\rho<1$ with equality for suitable copulas. For $\rho=0$ equality holds for $\Pi$, and for $\rho=1$ the copula is comonotone and $\xi_\dir=\frac34$. For negative $\rho$ we pass from $C$ to $T_1C$, which changes the sign of $D_\dir$. Finally, $\Lambda(\rho)=\frac12\rho^2+O(\rho^3)$ shows that the constant $\frac12$ is optimal.

\emph{Blomqvist's $\beta$.} Here we use the method of \citet{OrendayLaresRockel2026}. Let $\ell(v)=2D_\dir(\frac12,v)$. Since
\[
2D(\tfrac12,v)=\Pp(V\le v\,|\,U\le\tfrac12)-v
\]
is $1$-Lipschitz, so is its even part $\ell$, and $\ell(\frac12)=\frac12\beta$. As $\partial_1D_\dir(\cdot,v)$ has mean $\pm\ell(v)$ on the two halves of $(0,1)$, we get
\[
\xi_\dir\ge6\int_0^1\ell(v)^2dv\ge12\int_0^{|\beta|/2}s^2\,ds=\tfrac12|\beta|^3 .
\]
For $0\le\beta\le1$ equality holds for the function
\[
C(u,v)=uv+\min\{u,1-u\}\,\ell(v),\qquad\ell(v)=\bigl(\tfrac\beta2-|v-\tfrac12|\bigr)^+ ,
\]
which is a copula because its density $1\pm\ell'(v)$ is non-negative, and for negative $\beta$ we apply $T_1$ again.

\emph{Blest's coefficient.} Let $q(u)=\frac12u(1-u)-\frac1{12}$. Then $q'(u)=\frac12-u$, and integration by parts gives
\[
\nu-\rho=-24\iint q(u)\,\partial_1D_\fb(u,v)\,du\,dv .
\]
As $\int_0^1q^2du=\frac1{720}$, we obtain $(\nu-\rho)^2\le\frac{576}{720}\,\norm{D_\fb}_1^2=\frac2{15}\,\xi_\fb$. To see that the constant is optimal, let
\[
D(u,v)=c\,\varphi(v)\int_0^uq(s)\,ds
\]
with a Lipschitz function $\varphi$ which is even about $\frac12$ and vanishes at $0$ and $1$. For small $c>0$ the density $1+c\,q(u)\varphi'(v)$ of $\Pi+D$ is positive, so $\Pi+D$ is a copula. Moreover, $D=D_\fb$, and $(\nu-\rho)^2/\xi_\fb\to\frac2{15}$ if $\varphi$ tends to $1$ in $L^2(0,1)$.
\end{proof}

Consequently, $\rho$ and $\beta$ depend only on the direction, $\nu$ depends on direction and feedback, and none of these three coefficients is influenced by volatility or leverage. The lower bound in \eqref{eq:betaregion} sharpens the inequality $|\beta|^3\le2\,\xi$ of \citet{OrendayLaresRockel2026}.

We point out that other coefficients behave differently. Spearman's footrule $6\int_0^1C(u,u)\,du-2$ depends on $D_\dir$ and $D_\vol$, because $D_\lev(u,u)$ and $D_\fb(u,u)$ are odd about $\frac12$. For Kendall's $\tau=4\iint C\,dC-1$ the parities of the four parts and integration by parts yield
\begin{equation}\label{eq:tau}
\tau=\tfrac23\,\rho+8\Bigl(\iint D_\dir\,dD_\vol+\iint D_\lev\,dD_\fb\Bigr).
\end{equation}
Therefore, the difference between $\tau$ and $\frac23\rho$ consists precisely of the interactions of direction with volatility and of leverage with feedback. In particular, $\tau=\frac23\rho$ if there is neither volatility nor leverage.

For volatility models as in Proposition~\ref{prop:garch} we have $D_\dir=D_\fb=0$, and hence
\[
\rho=\beta=\nu=\tau=0 .
\]
Thus none of these coefficients detects the dependence in such a model, whereas $\xi=\xi_\vol+\xi_\lev$ does.

The symmetries of a copula show immediately which parts are present.

\begin{proposition}\label{prop:other}
\begin{enumerate}
\item[(a)] If $C$ is radially symmetric, i.e.\ $(U,V)$ and $(1-U,1-V)$ have the same law, then $\xi_\lev=\xi_\fb=0$. This covers all elliptical copulas and the Frank copula.
\item[(b)] If $C$ is jointly symmetric, i.e.\ $T_1C=T_2C=C$, then $\xi=\xi_\vol$. In this case every measure of concordance vanishes, although $\xi>0$ unless $C=\Pi$.
\end{enumerate}
\end{proposition}
\begin{proof}
In (a) we have $S_1S_2D=D$, while $S_1S_2=-1$ on $D_\lev$ and $D_\fb$. In (b) we have $S_1D=S_2D=D$, so $D=D_\vol$, and every measure of concordance changes its sign under $T_1$.
\end{proof}

\subsection{Examples and their consequences for modelling}\label{sec:examples}

We now compute the four parts for some popular copula families. For the Gaussian copula they can be given explicitly.

\begin{proposition}\label{prop:gauss}
For the Gaussian copula with correlation $r$ we have $\xi_\lev=\xi_\fb=0$ and
\begin{align*}
\xi_\dir&=\frac3{2\pi}\Bigl[\arcsin\frac{1+r^2}2-\arcsin\frac{1-r^2}2\Bigr]&&=\frac{\sqrt3}\pi\,r^2+O(r^6),\\
\xi_\vol&=\frac3{2\pi}\Bigl[\arcsin\frac{1+r^2}2+\arcsin\frac{1-r^2}2\Bigr]-\frac12&&=\frac{\sqrt3}{6\pi}\,r^4+O(r^8).
\end{align*}
\end{proposition}
\begin{proof}
Let $D_r=C_r-\Pi$. As $T_1C_r=T_2C_r=C_{-r}$, we have
\[
D_\vol=\tfrac12(D_r+D_{-r}),\qquad D_\dir=\tfrac12(D_r-D_{-r}).
\]
Let $Y_1,Y_2$ be conditionally independent given $X$ with correlations $r$ and $\pm r$ to $X$, and let $Y_3$ be independent of them. Then
\[
\langle D_r,D_{\pm r}\rangle_1=\Pp(Y_1\le Y_3,\,Y_2\le Y_3)-\tfrac13,
\]
and $Y_1-Y_3$, $Y_2-Y_3$ have correlation $\frac12(1\pm r^2)$. The orthant formula gives
\[
6\,\langle D_r,D_{\pm r}\rangle_1=\frac3\pi\arcsin\frac{1\pm r^2}2-\frac12 ,
\]
and expanding the squared norms of $D_\vol$ and $D_\dir$ yields the claim.
\end{proof}
Hence a stationary Gaussian process exhibits volatility clustering, but only of fourth order in its autocorrelation. If the autocorrelation is $0.1$, for example, then $\xi_\dir\approx0.0055$ and $\xi_\vol\approx0.00001$.

Table~\ref{tab:ex} contains further examples. The first group consists of the most common one-parameter families, together with the Student copula with four degrees of freedom. To make them comparable, we have chosen the parameters such that $\rho=\frac12$ in each case. The second group contains copulas with $\rho=0$ which are used for returns, namely the Student copula with correlation $0$, whose coefficient $\xi$ is known explicitly \citep{Fuchs2026}, and the copulas of two successive values of the processes
\begin{equation}\label{eq:tarch}
X_{t+1}=\sigma_{t+1}\varepsilon_{t+1},\qquad\sigma_{t+1}^2=1+\bigl(\alpha+\gamma\,\one_{X_t<0}\bigr)X_t^2,
\end{equation}
with standard normal innovations, i.e.\ of an ARCH(1) process ($\gamma=0$) and of its asymmetric version \citep{GlostenJagannathanRunkle1993}.
\begin{table}[t]
\centering
\begin{tabular}{lcccccc}
\toprule
Copula & $\rho$ & $\xi$ & $\xi_\dir$ & $\xi_\vol$ & $\xi_\lev$ & $\xi_\fb$\\
\midrule
Gauss & $0.5$ & 0.1557 & 0.1489 & 0.0068 & 0 & 0\\
Frank & $0.5$ & 0.1547 & 0.1509 & 0.0038 & 0 & 0\\
Student, 4 degrees of freedom & $0.5$ & 0.1674 & 0.1498 & 0.0177 & 0 & 0\\
Gumbel & $0.5$ & 0.1670 & 0.1493 & 0.0107 & 0.0023 & 0.0047\\
Clayton & $0.5$ & 0.1815 & 0.1490 & 0.0089 & 0.0070 & 0.0165\\
\midrule
Student, 4 degrees of freedom & $0$ & 0.0052 & 0 & 0.0052 & 0 & 0\\
ARCH(1), $\alpha=0.5$ & $0$ & 0.0113 & 0 & 0.0113 & 0 & 0\\
asymmetric ARCH(1), $\alpha=0.2$, $\gamma=0.6$ & $0$ & 0.0117 & 0 & 0.0092 & 0.0025 & 0\\
\bottomrule
\end{tabular}
\medskip
\caption{The four parts for some copulas, computed by quadrature from the exact conditional laws.}
\label{tab:ex}
\end{table}

Table~\ref{tab:ex} has three consequences for applications. First, the directional parts in the upper half of the table are almost equal, and by Theorem~\ref{thm:rho} they cannot be smaller than $\Lambda(\frac12)\approx0.136$. If one fits a one-parameter family by means of $\rho$, one essentially fixes $\xi_\dir$, which makes up between $82$ and $98$ per cent of $\xi$, while the remaining parts are determined by the choice of the family. The values of $\xi_\vol$ differ by a factor of more than four, and $\xi_\lev$ is present or absent by construction. Moreover, Gumbel and Clayton copulas are symmetric and can therefore exhibit leverage only together with feedback. Hence the choice of a family always implies a choice of the volatility and the leverage part.

Second, none of the families in the upper half is suitable for the serial dependence of returns, where $\xi_\dir$ is close to $0$, for if $\xi_\dir$ tends to $0$ within one of these families, then so do all other parts, except for the Student copula. The Student copula with correlation $0$ is pure volatility, but it cannot describe leverage, and neither can any other elliptical copula. This supports the use of models which separate sign and magnitude from the outset, such as those based on v-transforms \citep{McNeil2021,BladtMcNeil2022,DiasHanMcNeil2027}.

Third, the values in the lower half look small, even if they are compared with the maximal value $\frac14$ for the sum of volatility and leverage. There are two reasons for this. On the one hand, Proposition~\ref{prop:ceiling} will show that the maximal value is much smaller once the laws of the volatility and of the innovation are given, and that ARCH(1) processes attain it. On the other hand, $\xi$ puts little weight on the tails by Remark~\ref{rem:tails}. For the ARCH(1) process in the table, the predictability $\xi^v$ of exceedances at the level $v=0.05$ is $0.053$, almost five times as large as $\xi$.

\section{The exact range of the four parts}\label{sec:range}

\subsection{Results}

\begin{figure}[t]
\centering
\begin{tikzpicture}[scale=15]
\fill[black!12] (0,0)--(0.25,0)--(0.0625,0.1875)--(0,0.125)--cycle;
\draw[thick] (0,0)--(0.25,0)--(0.0625,0.1875)--(0,0.125)--cycle;
\draw[->] (0,0)--(0.29,0) node[below] {$\xi_\vol$};
\draw[->] (0,0)--(0,0.225) node[left] {$\xi_\lev$};
\node[below] at (0.25,0) {$\frac14$}; \node[left] at (0,0.125) {$\frac18$};
\node[above right] at (0.0625,0.1875) {$(\frac1{16},\frac3{16})$};
\node[below left] at (0,0) {$0$};
\end{tikzpicture}\hspace{1.5cm}
\begin{tikzpicture}[scale=5]
\fill[black!12] (0,0)--(0.3354,0.0000)--(0.3357,0.0001)--(0.3517,0.0041)--(0.3672,0.0084)--(0.3822,0.0131)--(0.3970,0.0183)--(0.4121,0.0240)--(0.4281,0.0308)--(0.4451,0.0386)--(0.4616,0.0468)--(0.4777,0.0556)--(0.4935,0.0649)--(0.5093,0.0750)--(0.5253,0.0860)--(0.5415,0.0982)--(0.5583,0.1117)--(0.5758,0.1269)--(0.6000,0.1500)--(0.1500,0.6000)--(0.1269,0.5758)--(0.1117,0.5583)--(0.0982,0.5415)--(0.0860,0.5253)--(0.0750,0.5093)--(0.0649,0.4935)--(0.0556,0.4777)--(0.0468,0.4616)--(0.0386,0.4451)--(0.0308,0.4281)--(0.0240,0.4121)--(0.0183,0.3970)--(0.0131,0.3822)--(0.0084,0.3672)--(0.0041,0.3517)--(0.0001,0.3357)--(0.0000,0.3354)--cycle;
\draw[dashed] (0.45,0)--(0.6,0.15) (0.15,0.6)--(0,0.45);
\draw[thick] (0,0)--(0.3354,0.0000)--(0.3357,0.0001)--(0.3517,0.0041)--(0.3672,0.0084)--(0.3822,0.0131)--(0.3970,0.0183)--(0.4121,0.0240)--(0.4281,0.0308)--(0.4451,0.0386)--(0.4616,0.0468)--(0.4777,0.0556)--(0.4935,0.0649)--(0.5093,0.0750)--(0.5253,0.0860)--(0.5415,0.0982)--(0.5583,0.1117)--(0.5758,0.1269)--(0.6000,0.1500)--(0.1500,0.6000)--(0.1269,0.5758)--(0.1117,0.5583)--(0.0982,0.5415)--(0.0860,0.5253)--(0.0750,0.5093)--(0.0649,0.4935)--(0.0556,0.4777)--(0.0468,0.4616)--(0.0386,0.4451)--(0.0308,0.4281)--(0.0240,0.4121)--(0.0183,0.3970)--(0.0131,0.3822)--(0.0084,0.3672)--(0.0041,0.3517)--(0.0001,0.3357)--(0.0000,0.3354)--cycle;
\draw[->] (0,0)--(0.76,0) node[below] {$\xi_\dir$};
\draw[->] (0,0)--(0,0.72) node[left] {$\xi_\fb$};
\fill (0.6,0.15) circle (0.25pt) node[right] {$(\frac12+a,b)$};
\fill (0.15,0.6) circle (0.25pt) node[above right] {$(b,\frac12+a)$};
\fill (0.3354,0) circle (0.25pt); \fill (0,0.3354) circle (0.25pt);
\node[below] at (0.3354,0) {$x_0$};
\node[below left] at (0,0) {$0$};
\end{tikzpicture}
\caption{Left: the range $\mathcal Q$ of $(\xi_\vol,\xi_\lev)$. Right: the section of $\mathcal R$ at $(\xi_\vol,\xi_\lev)=(a,b)=(0.1,0.15)$ according to Theorem~\ref{thm:range}(d), with $x_0=\frac34\sqrt{1-\frac{16}3b}\approx0.335$. The edge between the two corners lies on the line given by the first bound in \eqref{eq:poly}. The dashed lines show the second bound, which touches the section only in these corners.}\label{fig:range}
\end{figure}
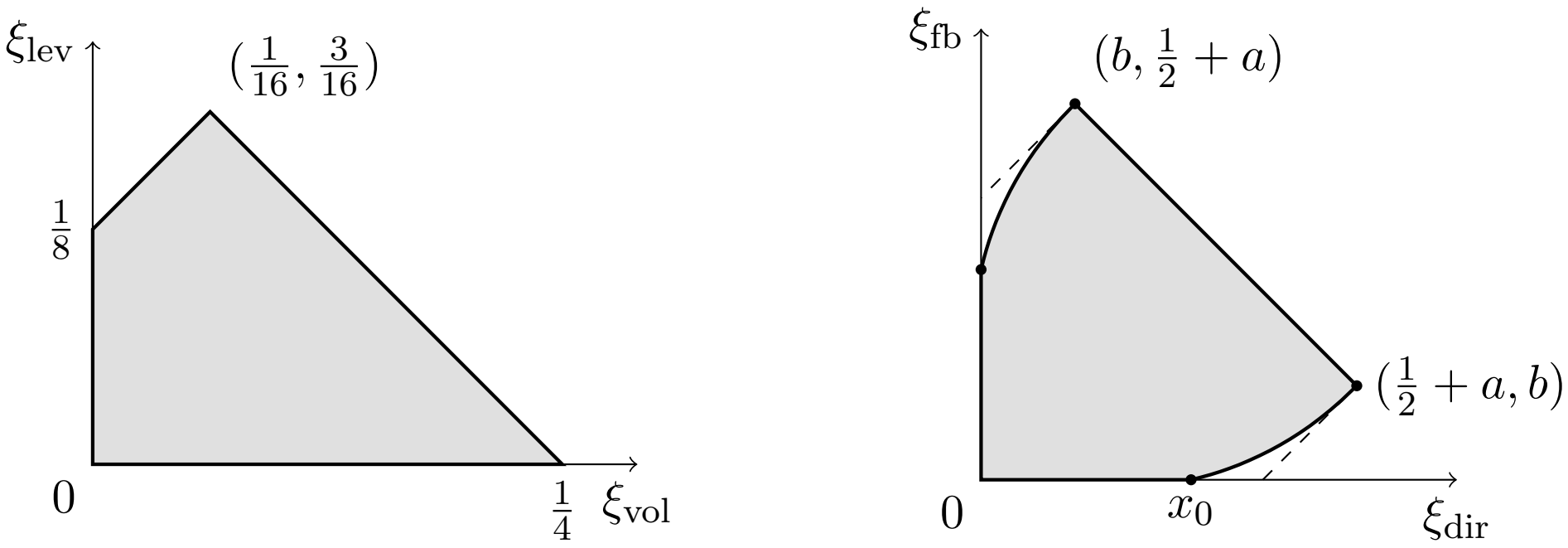

The size of the four parts can only be judged if their possible values are known. In this section we therefore determine which values the four parts can attain. We collect the four parts of a copula $C$ in the vector
\[
\Xi(C)=\bigl(\xi_\vol(C),\,\xi_\lev(C),\,\xi_\dir(C),\,\xi_\fb(C)\bigr)\in\R^4 ,
\]
and study the set of all possible values,
\begin{equation}\label{eq:R}
\mathcal R=\bigl\{\Xi(C):C\text{ is a copula}\bigr\}.
\end{equation}
An important role is played by the closed convex quadrilateral
\begin{equation}\label{eq:Q}
\mathcal Q=\Bigl\{(a,b)\in\R^2:\ a\ge0,\ b\ge0,\ a+b\le\tfrac14,\ b\le a+\tfrac18\Bigr\}
\end{equation}
with the vertices $(0,0)$, $(\frac14,0)$, $(\frac1{16},\frac3{16})$ and $(0,\frac18)$, see Figure~\ref{fig:range}.

\begin{theorem}\label{thm:range}
Let $\mathcal R$ and $\mathcal Q$ be the sets in \eqref{eq:R} and \eqref{eq:Q}.
\begin{enumerate}
\item[(a)] $\mathcal R$ is compact and convex, and invariant under exchanging $\xi_\dir$ and $\xi_\fb$.
\item[(b)] The projection of $\mathcal R$ to the first two coordinates is $\mathcal Q$, i.e.
\begin{equation}\label{eq:proj}
\bigl\{\bigl(\xi_\vol(C),\xi_\lev(C)\bigr):C\text{ is a copula}\bigr\}=\mathcal Q .
\end{equation}
\item[(c)] For every copula,
\begin{equation}\label{eq:poly}
\xi_\dir+\xi_\fb\le\tfrac12+\xi_\vol+\xi_\lev,\qquad |\xi_\dir-\xi_\fb|\le\tfrac12+\xi_\vol-\xi_\lev .
\end{equation}
Conversely, for every $(a,b)\in\mathcal Q$ the set $\mathcal R$ contains $(a,b,d,r)$ for all $(d,r)$ in the triangle with vertices $(0,0)$, $(\frac12+a,b)$, $(b,\frac12+a)$. In particular, for each $(a,b)\in\mathcal Q$ there are copulas with equality in both inequalities \eqref{eq:poly}.
\item[(d)] Let $a+b=\frac14$ with $0\le b\le\frac3{16}$, and put $h=\frac12\bigl(1-\sqrt{1-\frac{16}3b}\,\bigr)\in[0,\frac12]$. The section $\{(d,r):(a,b,d,r)\in\mathcal R\}$ is the convex hull of the point $(0,0)$, the curve
\begin{equation}\label{eq:curve}
\begin{aligned}
r_\alpha&=\tfrac34\int_{\{w_\alpha>0\}}\bigl[x(1-w_\alpha)^2+(1-2x)w_\alpha^2\bigr]dx,\\
d_\alpha&=r_\alpha+\tfrac34(1-2h)+3\int_0^hx\,w_\alpha\,dx,
\end{aligned}\qquad 0\le\alpha\le1,
\end{equation}
and its mirror image $\{(r_\alpha,d_\alpha)\}$. Here $x\in(0,h)$, $w_\alpha(x)=0$ if $\frac x{1-x}\le\alpha^2$, and $w_\alpha(x)=\min\{1,\frac x{\alpha(1-x)}\}$ otherwise, where $w_0=1$.
\item[(e)] If $\xi_\fb=0$, then
\begin{equation}\label{eq:axis}
\xi_\dir\le\tfrac34\sqrt{1-\tfrac{16}3\,\xi_\lev}-\bigl(\tfrac14-\xi_\vol-\xi_\lev\bigr).
\end{equation}
For $\xi_\lev\le3\,\xi_\vol$ this is sharp: all $(a,b,d,0)$ with $(a,b)\in\mathcal Q$, $b\le3a$ and $d\ge0$ satisfying \eqref{eq:axis} belong to $\mathcal R$.
\end{enumerate}
\end{theorem}

The curve \eqref{eq:curve} starts for $\alpha=0$ in the point $(\frac12+a,b)$ and ends in $(\frac34(1-2h),0)=(\frac34\sqrt{1-\frac{16}3b},0)$, which it reaches for $\alpha^2=\frac h{1-h}$. The integrals are elementary, since $\int\frac{x^2}{1-x}dx=-x-\frac{x^2}2-\log(1-x)$. For $0<b\le\frac3{16}$ and $0<\alpha^2<\frac h{1-h}$ the points $(d_\alpha,r_\alpha)$ are pairwise different, and each of them maximizes the functional $d-\lambda r$ with $\lambda=\frac{1+\alpha}{1-\alpha}$ on the section. Therefore, the section has infinitely many extreme points, and $\mathcal R$ is not a polytope. The condition $b\le3a$ in (e) describes the triangle with the vertices $(0,0)$, $(\frac14,0)$, $(\frac1{16},\frac3{16})$, which makes up $\frac67$ of the area of $\mathcal Q$.

Adding the inequalities \eqref{eq:poly} we get $\xi_\dir\le\frac12+\xi_\vol$ and $\xi_\fb\le\frac12+\xi_\vol$. Theorem~\ref{thm:range} yields the exact range of any two of the parts.

\begin{corollary}\label{cor:proj}
The range of $(\xi_\vol,\xi_\lev)$ is $\mathcal Q$. With
\[
\mathcal T=\bigl\{(a,d):0\le a\le\tfrac14,\ 0\le d\le\tfrac12+a\bigr\}
\]
the ranges of the other pairs are
\begin{align*}
(\xi_\vol,\xi_\dir),\ (\xi_\vol,\xi_\fb),\ (\xi_\vol+\xi_\lev,\ \xi_\dir+\xi_\fb)&:\quad\mathcal T,\\
(\xi_\lev,\xi_\dir),\ (\xi_\lev,\xi_\fb)&:\quad\{(b,d):0\le b\le\tfrac3{16},\ 0\le d\le\tfrac34-b\},\\
(\xi_\dir,\xi_\fb)&:\quad\{(d,r):d,r\ge0,\ d+r\le\tfrac34\}.
\end{align*}
\end{corollary}
\begin{proof}
The inclusions follow from \eqref{eq:poly} and $\mathcal Q$; for instance, $\xi_\dir\le\frac12+\xi_\vol\le\frac34-\xi_\lev$. By Theorem~\ref{thm:range}(c), the pairs in the first line occur with $\xi_\lev=0$, those in the second line with $\xi_\vol=\frac14-\xi_\lev$, and those in the third line with $\xi_\vol=\frac14$, $\xi_\lev=0$. Here we use that the triangle in (c) contains the segment from $(0,0)$ to $(\frac12+a,b)$, so every $\xi_\dir\in[0,\frac12+a]$ occurs, and similarly for $\xi_\fb$ and $\xi_\dir+\xi_\fb$.
\end{proof}

\begin{corollary}\label{cor:half}
For every copula,
\[
\xi_\vol+\xi_\lev\ge\tfrac12\bigl(\xi-\tfrac12\bigr).
\]
In particular, if $\xi(C)>\frac12$, then the magnitude $M'$ depends on $U$.
\end{corollary}
\begin{proof}
By \eqref{eq:poly}, $\xi\le\frac12+2(\xi_\vol+\xi_\lev)$.
\end{proof}
The value $\xi=\frac12$ with $\xi_\vol+\xi_\lev=0$ is attained if the sign of $V-\frac12$ is a function of $U$ while $M'$ is independent of $U$. Thus the sign alone gives at most $\frac12$ and the magnitude alone at most $\frac14$. The remaining quarter only arises if both are predictable at the same time.

\subsection{Proof of Theorem~\ref{thm:range}}

\emph{Preparations.} Let $M$, $M'$, $G_\pm$ and $H_\pm$ be as in \eqref{eq:M}--\eqref{eq:H}, and put
\[
\bar G=\tfrac12(G_++G_-),\qquad\Delta=\tfrac12(G_+-G_-).
\]
All double integrals are over $(m,t)\in(0,1)^2$. Since $\int_0^1\bar G\,dm=t$, Theorem~\ref{thm:mag} gives
\begin{equation}\label{eq:r1}
\begin{gathered}
\xi_\vol=\tfrac32\iint\bar G^2-\tfrac12=\tfrac32\iint(1-\bar G)^2-\tfrac12,\qquad \xi_\lev=\tfrac32\iint\Delta^2,\\
\xi_\dir=\tfrac32\iint\bigl(\tfrac{H_+-H_-}2\bigr)^2,\qquad\xi_\fb=\tfrac32\iint\bigl(\tfrac{H_++H_-}2\bigr)^2,\qquad|H_\pm|\le1-G_\pm .
\end{gathered}
\end{equation}

\emph{Pairs of conditional laws.} Let $\mathcal P$ be the set of all pairs $P=(P_+,P_-)$ of probability measures on $[0,1]$. With the topology of weak convergence, this is a compact metrizable space. A copula assigns to every $m\in(0,1)$ an element of $\mathcal P$, namely the pair of the conditional laws of $V$ given $U=\frac{1+m}2$ and $U=\frac{1-m}2$. Since the variable $m$ occurs in \eqref{eq:r1} only as an integration variable, $\Xi(C)$ depends only on the distribution $\mu$ of this pair on $\mathcal P$ if $m$ is uniformly distributed, and
\[
\Xi(C)=\int_{\mathcal P}\Phi\,d\mu,\qquad \Phi(P)=\tfrac32\int_0^1\Bigl(\bar G^2,\ \Delta^2,\ \bigl(\tfrac{H_+-H_-}2\bigr)^2,\ \bigl(\tfrac{H_++H_-}2\bigr)^2\Bigr)dt-(\tfrac12,0,0,0),
\]
where $G_\pm,H_\pm$ are now formed with $P_\pm$. The function $\Phi$ is continuous, since weak convergence implies convergence of the distribution functions almost everywhere.

\begin{lemma}\label{lem:pairs}
Let $\mu$ be a probability measure on $\mathcal P$ with
\begin{equation}\label{eq:unif}
\int_{\mathcal P}\bar G(t)\,d\mu=t\qquad\text{for all }t\in(0,1).
\end{equation}
Then $\int\Phi\,d\mu\in\mathcal R$. Conversely, every element of $\mathcal R$ is of this form.
\end{lemma}
\begin{proof}
The second statement is clear. For the first one, let $\mu'$ be the image of $\mu$ under the reflection of both measures $P_\pm$ at $\frac12$. This reflection does not change $G_\pm$ and changes the sign of both $H_\pm$, so $\Phi$ is invariant, and $\tilde\mu=\frac12(\mu+\mu')$ has the same integral of $\Phi$. The mean $\int\frac12(P_++P_-)\,d\tilde\mu$ is symmetric about $\frac12$, and by \eqref{eq:unif} it is the uniform distribution. As $\mathcal P$ is a compact metric space, there is a measurable map from $(0,1)$ to $\mathcal P$ which transports the Lebesgue measure to $\tilde\mu$. It defines a kernel, and hence a copula.
\end{proof}
Therefore, only the uniform distribution of $M'$ has to be taken into account, while the sign of $V-\frac12$ is unrestricted. In particular, the determination of $\mathcal R$ is a linear programming problem for $\mu$, similar to optimal transport. We now prove the five statements of the theorem.

\emph{(a)} The set of all $\mu$ with \eqref{eq:unif} is convex, and it is compact in the weak topology because \eqref{eq:unif} is equivalent to equations for integrals of continuous functions on $\mathcal P$. Since $\mu\mapsto\int\Phi\,d\mu$ is affine and continuous, $\mathcal R$ is compact and convex. Reflecting only $P_-$ at $\frac12$ changes the sign of $H_-$ and leaves $G_\pm$ unchanged, which exchanges $\xi_\dir$ and $\xi_\fb$.

\emph{(b)} Since $0\le G_\pm\le1$, we have $G_\pm^2\le G_\pm$ and
\[
\xi_\vol+\xi_\lev=\tfrac32\iint\tfrac{G_+^2+G_-^2}2-\tfrac12\le\tfrac32\iint\bar G-\tfrac12=\tfrac34-\tfrac12=\tfrac14 .
\]
Moreover $|\Delta|\le\min\{\bar G,1-\bar G\}$. We use the first bound for $t<\frac12$ and the second one for $t>\frac12$. As $\int_0^1\bar G\,dm=t$,
\[
\int_0^1\Delta^2dm\le\begin{cases}\int\bar G^2dm=t^2+\int(\bar G-t)^2dm,&t<\frac12,\\ \int(1-\bar G)^2dm=(1-t)^2+\int(\bar G-t)^2dm,&t>\frac12,\end{cases}
\]
and integration over $t$ yields $\xi_\lev\le\frac32\cdot\frac1{12}+\xi_\vol=\frac18+\xi_\vol$. Hence $(\xi_\vol,\xi_\lev)\in\mathcal Q$.

By (a) it remains to realize the vertices of $\mathcal Q$. We only specify $M'$ and let the sign of $V-\frac12$ be fair and independent. The vertex $(0,0)$ belongs to $\Pi$ and $(\frac14,0)$ to $M'=M$. For $(\frac1{16},\frac3{16})$ let
\begin{equation}\label{eq:corner}
M'=\tfrac12M\ \text{ if }U>\tfrac12,\qquad M'=\tfrac12+\tfrac12M\ \text{ if }U<\tfrac12 .
\end{equation}
Then $M'$ is a function of $U$, so $G_\pm\in\{0,1\}$ and $\xi_\vol+\xi_\lev=\frac14$. As $G_-=0$ for $t<\frac12$ and $G_+=1$ for $t>\frac12$, we have $|\Delta|=\bar G$ and $|\Delta|=1-\bar G$, respectively, and hence $\xi_\lev=\frac18+\xi_\vol$. If in \eqref{eq:corner} we replace $M$ by a uniform variable independent of $U$, we still have $\xi_\lev=\frac18+\xi_\vol$, but now $\xi_\vol=0$, because $G_\pm$ does not depend on $m$. This is the vertex $(0,\frac18)$.

\emph{(c)} Put $A_\pm=1-G_\pm$, so $|H_\pm|\le A_\pm$. Then
\begin{align*}
\bigl(\tfrac{H_+-H_-}2\bigr)^2+\bigl(\tfrac{H_++H_-}2\bigr)^2&=\tfrac12(H_+^2+H_-^2)\le\tfrac12(A_+^2+A_-^2)=(1-\bar G)^2+\Delta^2,\\
\Bigl|\bigl(\tfrac{H_+-H_-}2\bigr)^2-\bigl(\tfrac{H_++H_-}2\bigr)^2\Bigr|&=|H_+H_-|\le A_+A_-=(1-\bar G)^2-\Delta^2 .
\end{align*}
Integration and \eqref{eq:r1} give \eqref{eq:poly}.
For the converse let $(a,b)\in\mathcal Q$, and take the functions $G_\pm$ of a copula with $(\xi_\vol,\xi_\lev)=(a,b)$. We define pairs $(P_+,P_-)$ with these $G_\pm$ by prescribing the sign of $V-\frac12$, using Lemma~\ref{lem:pairs}. If the sign is fair and independent, $H_\pm=0$ and $\xi_\dir=\xi_\fb=0$. If it is that of $U-\frac12$, then $H_\pm=\pm(1-G_\pm)$, and \eqref{eq:r1} gives $(\xi_\dir,\xi_\fb)=(\frac12+a,b)$. If it is always positive, then $(\xi_\dir,\xi_\fb)=(b,\frac12+a)$. The rest follows from convexity.

\emph{(d)} \emph{Reduction to a transport problem.} If $\xi_\vol+\xi_\lev=\frac14$, then $G_\pm\in\{0,1\}$ almost everywhere, that is, $M'$ is a function of $U$. Hence for every $m$ there are numbers $t_\pm$ with $M'=t_\pm$ for $U=\frac{1\pm m}2$, and $H_\pm(m,t)=s_\pm\one_{t<t_\pm}$ with $s_\pm\in[-1,1]$. We have
\begin{equation}\label{eq:levt}
\xi_\lev=\tfrac38\int_0^1|t_+-t_-|\,dm,\qquad \int_0^1\bigl(f(t_+)+f(t_-)\bigr)dm=2\int_0^1f(t)\,dt
\end{equation}
for all integrable $f$. Let $0<\alpha<1$, $\kappa=\frac\alpha{2(1-\alpha)}$ and $\lambda=1+4\kappa=\frac{1+\alpha}{1-\alpha}$. We maximize $\xi_\dir-\lambda\,\xi_\fb$ for given $\xi_\lev=b$. By \eqref{eq:r1} and
\[
\bigl(\tfrac{p-q}2\bigr)^2-\lambda\bigl(\tfrac{p+q}2\bigr)^2=-\kappa(p^2+q^2)-(1+2\kappa)\,pq,
\]
a value $m$ with $x=\min(t_+,t_-)$, $y=\max(t_+,t_-)$ and corresponding signs $s,s'$ contributes
\[
\tfrac32\bigl[-\kappa(xs^2+ys'^2)-(1+2\kappa)\,x\,ss'\bigr].
\]
This is homogeneous in $(s,s')$, so its maximum over $[-1,1]^2$ is $0$ or is attained on the boundary of the square. Since $\frac{1+2\kappa}{2\kappa}=\frac1\alpha>1$, we may take $|s|=1$, and then $s'=-ws$ with $w=\min\{1,\frac x{\alpha y}\}$ is optimal. The maximum is $\frac32\,y\,g(\frac xy)$ with
\[
g(\eta)=\begin{cases}0,&\eta\le\alpha^2,\\ \kappa\bigl(\eta^2/\alpha^2-\eta\bigr),&\alpha^2\le\eta\le\alpha,\\ \eta-\kappa(1-\eta),&\eta\ge\alpha .\end{cases}
\]
The function $g$ is continuous, convex and non-decreasing on $[0,1]$, with $g(1)=1$. For $\theta\in\R$ put $K(x,y)=\theta y-(\theta+1)x+y\,g(\frac xy)$, $x\le y$. As $\int(x+y)\,dm=1$, \eqref{eq:levt} yields
\begin{equation}\label{eq:Kbound}
\xi_\dir-\lambda\,\xi_\fb\le\tfrac32\int_0^1y\,g(\tfrac xy)\,dm=\tfrac34-(4\theta+2)\,b+\tfrac32\int_0^1K(x,y)\,dm .
\end{equation}
It remains to bound the last integral. It is the profit of a transport of the uniform distribution on $(0,1)$ to itself with a symmetric profit function, and we solve this problem by duality.

\emph{Dual potential.} Let $0<h<\frac12$ and $\eta_h=\frac h{1-h}$. By $\chi'$ we denote the right derivative of a convex function $\chi$. We choose $\theta$ such that $K(h,1-h)=0$. Then $K(x,y)=y\,\chi(\frac xy)$ with the convex function
\[
\chi(\eta)=\theta-(\theta+1)\eta+g(\eta),
\]
which vanishes in $\eta_h$ and in $1$. By convexity, $\chi\le0$ on $[\eta_h,1]$, while $\chi\ge0$ and $\chi'\le0$ on $[0,\eta_h]$. This has two consequences. First,
\begin{equation}\label{eq:Kneg}
K(x,y)\le0\qquad\text{if }\tfrac xy\ge\eta_h .
\end{equation}
Second, the partial derivatives of $K$ satisfy
\begin{equation}\label{eq:Kmon}
\partial_xK(x,y)=\chi'\bigl(\tfrac xy\bigr)\le0,\qquad\partial_yK(x,y)=\bigl(\chi-\eta\,\chi'\bigr)\bigl(\tfrac xy\bigr)\ge0\qquad\text{if }\tfrac xy\le\eta_h .
\end{equation}
Define $\psi:(0,1)\to\R$ by $\psi=0$ on $[h,1-h]$ and
\[
\psi(x)=-\int_x^h\chi'\bigl(\tfrac\zeta{1-\zeta}\bigr)d\zeta,\qquad\psi(1-x)=\int_x^h\bigl(\chi-\eta\,\chi'\bigr)\bigl(\tfrac\zeta{1-\zeta}\bigr)d\zeta,\qquad 0<x<h .
\]
For $\zeta<h$ we have $\frac\zeta{1-\zeta}<\eta_h$, so \eqref{eq:Kmon} shows that both integrals are non-negative. Hence $\psi\ge0$. Moreover, integrating the derivative of $\zeta\mapsto K(\zeta,1-\zeta)$ from $x$ to $h$ we get
\begin{equation}\label{eq:psieq}
\psi(x)+\psi(1-x)=K(x,1-x)\qquad\text{for }0<x\le h .
\end{equation}
We claim that
\begin{equation}\label{eq:dual}
K(x,y)\le\psi(x)+\psi(y)\qquad\text{for all }0<x\le y<1 .
\end{equation}
If $\frac xy\ge\eta_h$, this follows from \eqref{eq:Kneg} and $\psi\ge0$. Therefore, let $\frac xy<\eta_h$. Then $x\ge h$ and $y\le1-h$ cannot hold at the same time, and three cases remain.

\emph{Case 1: $x\le h$ and $y\ge1-h$.} Let $x'=1-y\le h$. Then $K(x',y)=\psi(x')+\psi(y)$ by \eqref{eq:psieq}, and since $\psi'(\zeta)=\chi'(\frac\zeta{1-\zeta})$ for almost all $\zeta<h$, we obtain
\[
K(x,y)-\psi(x)-\psi(y)=\int_{x'}^x\Bigl[\chi'\bigl(\tfrac\zeta y\bigr)-\chi'\bigl(\tfrac\zeta{1-\zeta}\bigr)\Bigr]d\zeta .
\]
Recall that $\chi'$ is non-decreasing. If $x\ge x'$, then $1-\zeta\le1-x'=y$ for all $\zeta\in[x',x]$, and the integrand is $\le0$. If $x<x'$, then $1-\zeta\ge y$ for all $\zeta\in[x,x']$, so the integrand is $\ge0$, and the integral from $x'$ to $x$ is again $\le0$.

\emph{Case 2: $x<h$ and $y<1-h$.} By \eqref{eq:Kmon}, $K$ is non-decreasing in the second variable on $[y,1-h]$. Hence Case 1, $\psi(1-h)=0$ and $\psi\ge0$ yield
\[
K(x,y)\le K(x,1-h)\le\psi(x)+\psi(1-h)=\psi(x)\le\psi(x)+\psi(y).
\]

\emph{Case 3: $x>h$ and $y>1-h$.} By \eqref{eq:Kmon}, $K$ is non-increasing in the first variable on $[h,x]$, and similarly
\[
K(x,y)\le K(h,y)\le\psi(h)+\psi(y)=\psi(y)\le\psi(x)+\psi(y).
\]
This proves \eqref{eq:dual}.

\emph{Conclusion.} By \eqref{eq:dual} and the second formula in \eqref{eq:levt} with $f=\psi$, we have $\int_0^1K(x,y)\,dm\le2\int_0^1\psi\,dt$. Together with \eqref{eq:Kbound} this gives
\begin{equation}\label{eq:upper}
\xi_\dir-\lambda\,\xi_\fb\le\tfrac34-(4\theta+2)\,b+3\int_0^1\psi\,dt .
\end{equation}
We obtain equality for the following distribution of $(P_+,P_-)$. With probability $2h$ let $(t_+,t_-)=(x,1-x)$ with $x$ uniform on $(0,h)$, and $(s_+,s_-)=(1,-w_\alpha(x))$ if $w_\alpha(x)>0$ and $(0,0)$ otherwise. With probability $1-2h$ let $t_+=t_-$ be uniform on $(h,1-h)$ and $(s_+,s_-)=(1,-1)$. In the first case one of the two values $t_\pm$ is uniformly distributed on $(0,h)$ and the other one on $(1-h,1)$, and in the second case both are uniformly distributed on $(h,1-h)$. Hence the mean of the laws of $t_+$ and $t_-$ is the uniform distribution on $(0,1)$, which is condition \eqref{eq:unif}. Moreover, $\xi_\lev=\frac38\cdot2h(1-h)=\frac34h(1-h)=b$ if $h$ is as in the theorem.

We have equality in \eqref{eq:upper}, because equality holds in all estimates above. Indeed, the signs $s_\pm$ are chosen optimally, in the first case we have $K(x,1-x)=\psi(x)+\psi(1-x)$ by \eqref{eq:psieq}, and in the second case both sides of \eqref{eq:dual} vanish. It remains to check that $(\xi_\dir,\xi_\fb)=(d_\alpha,r_\alpha)$. By \eqref{eq:r1}, $\xi_\fb=\frac38\iint(H_++H_-)^2$, where the integral over $t$ is $x(1-w_\alpha)^2+(1-2x)w_\alpha^2$ for the first case with $w_\alpha(x)>0$ and $0$ otherwise, and $\xi_\dir-\xi_\fb=-\frac32\iint H_+H_-$, where $-\int_0^1H_+H_-dt$ equals $x\,w_\alpha$ in the first case and $t_+$ in the second one.

Consequently, for every $\lambda>1$ the point $(d_\alpha,r_\alpha)$ maximizes $d-\lambda r$ on the section. By (c), the points $(d_0,r_0)=(\frac12+a,b)$ and $(b,\frac12+a)$ maximize all functionals $d-\lambda r$ and $r-\lambda d$, respectively, with $-1\le\lambda\le1$. By symmetry and since $d,r\ge0$, the section and the convex hull in the theorem have the same support function. This proves (d) for $0<b<\frac3{16}$. For $b=0$ the assertion follows from (c). For $b=\frac3{16}$, that is $h=\frac12$, we choose $\theta=\kappa$. Then $\chi\ge0$ and $\chi'\le0$ on $[0,1]$, and the same argument applies.

\emph{(e)} Let $\xi_\fb=0$, so $H_+=-H_-$ for almost all $m$. We fix $m$ and denote by $P_\pm$ the conditional laws of $M'$ given $U=\frac{1\pm m}2$. Then $H_\pm(t)=\sigma_\pm((t,1])$ with signed measures $|\sigma_\pm|\le P_\pm$, and $\sigma_+=-\sigma_-$. Hence $|\sigma_\pm|\le P_+\wedge P_-$, the common part of $P_+$ and $P_-$. Let $k(t)=(P_+\wedge P_-)((t,1])$ and write
\[
1-G_+=k+e_+,\qquad1-G_-=k+e_- .
\]
Here $e_\pm(t)=p\,Q_\pm((t,1])$ with probability measures $Q_\pm$ and the same mass $p\le1$. By \eqref{eq:r1} and $H_\pm^2\le k^2$,
\begin{equation}\label{eq:dab}
\xi_\dir\le\tfrac12+\xi_\vol-\xi_\lev+\tfrac32\iint\bigl[k^2-(1-G_+)(1-G_-)\bigr]\,dm\,dt .
\end{equation}
Let $0<h<\frac12$ and $\omega=\frac h{1-2h}$. For fixed $m$ we have, since $\omega\ge0$ and $k,e_\pm\ge0$,
\begin{align*}
\int_0^1\bigl[\omega(G_+-G_-)^2+k^2-(1-G_+)(1-G_-)\bigr]dt
&=\int_0^1\bigl[\omega(e_+-e_-)^2-k(e_++e_-)-e_+e_-\bigr]dt\\
&\le\int_0^1\bigl[\omega(e_+^2+e_-^2)-(2\omega+1)\,e_+e_-\bigr]dt .
\end{align*}
Let $Z_+,Z_-$ be independent with laws $Q_+,Q_-$. As $e_\pm^2\le p\,e_\pm$ and $\int_0^1e_+e_-dt=p^2\,\E\min(Z_+,Z_-)$, the right-hand side is at most
\[
p^2\,\E\bigl[\omega(Z_++Z_-)-(2\omega+1)\min(Z_+,Z_-)\bigr]=p^2\,\E\bigl[\omega\max(Z_+,Z_-)-(\omega+1)\min(Z_+,Z_-)\bigr].
\]
With $\psi_0(t)=(\omega+1)(h-t)^++\omega(t-1+h)^+$ we have $\omega y-(\omega+1)x\le\psi_0(x)+\psi_0(y)$, because $\omega(1-h)=(\omega+1)h$. Since $\psi_0\ge0$ and $p\,Q_\pm\le P_\pm$, the last expression is at most $\int\psi_0\,d(P_++P_-)$. We integrate over $m$ and use $\int_0^1\psi_0\,dt=\frac12(2\omega+1)h^2$. Together with \eqref{eq:r1} and \eqref{eq:dab} we get
\[
\xi_\dir\le\tfrac12+\xi_\vol-\xi_\lev-4\omega\,\xi_\lev+\tfrac32(2\omega+1)h^2 .
\]
This holds for every $h\in(0,\frac12)$. If $\xi_\lev=\frac34h(1-h)$, the right-hand side equals $\frac12+\xi_\vol-\xi_\lev-\frac32h^2$, which is the right-hand side of \eqref{eq:axis}. For $\xi_\lev=0$ and $\xi_\lev=\frac3{16}$ let $h\to0$ and $h\to\frac12$.

\emph{Sharpness.} Let $b=\frac34h(1-h)$. The distribution in the proof of (d) with $\alpha=1$ gives equality in \eqref{eq:axis} with $\xi_\vol=\frac14-b$. We now modify the second case: with probability $1-2h$ let both $P_+$ and $P_-$ be the uniform distribution on $(h,1-h)$, still with the signs $\pm1$. This does not change $\xi_\lev$ and $\xi_\fb$, and all estimates above remain equalities, since $e_\pm=0$ and $H_\pm=\pm k$ there. However, now
\[
\xi_\vol=\tfrac32\Bigl[2h\cdot\tfrac{1+h}4+(1-2h)\cdot\tfrac{1+h}3\Bigr]-\tfrac12=\tfrac14h(1-h)=\tfrac b3
\]
by \eqref{eq:r1}. Hence the largest value of $\xi_\dir$ in \eqref{eq:axis} is attained for $(\xi_\vol,\xi_\lev)=(\frac14-b,b)$ and for $(\frac b3,b)$. As the right-hand side of \eqref{eq:axis} is linear in $\xi_\vol$, convexity of $\mathcal R$ gives the same for all $a$ in between, and also all smaller values of $\xi_\dir\ge0$, since $(a,b,0,0)\in\mathcal R$ by (c). \qed

\begin{remark}\label{rem:four}
For $\xi_\lev=0$ the range of the other three parts is described completely by (c). For $\xi_\lev>0$ Theorem~\ref{thm:range} gives the complete section if $\xi_\vol+\xi_\lev=\frac14$. If $a+b<\frac14$, it gives the edge between $(\frac12+a,b)$ and $(b,\frac12+a)$, and for $b\le3a$ also the end points on the axes. What remains open is the boundary between these points, see Proposition~\ref{prop:notshift}.
For $b>3a$ the bound \eqref{eq:axis} is not sharp in general. If $b=a+\frac18$, then $P_+$ and $P_-$ are concentrated on different halves of $(0,1)$, so $\xi_\fb=0$ even implies $\xi_\dir=0$.
\end{remark}

For $b\le3a$ the construction in the proof of (e) shows that the section contains the points $\bigl(d_\alpha-(\frac14-a-b),\,r_\alpha\bigr)$, i.e.\ a translate of the curve \eqref{eq:curve}. One might be tempted to expect that this translate is the missing part of the boundary. The following result shows that this is not true in general.

\begin{proposition}\label{prop:notshift}
Let $0<b<3a$ and $a+b<\frac14$, let $h$ be as in Theorem~\ref{thm:range}(d), and let $0<\alpha<1$ with $\alpha^2<\frac h{1-h}<\alpha$. Then the section of $\mathcal R$ at $(a,b)$ contains a point $(d,r)$ with
\[
d-\lambda r>\bigl(d_\alpha-(\tfrac14-a-b)\bigr)-\lambda\,r_\alpha,\qquad\lambda=\tfrac{1+\alpha}{1-\alpha}.
\]
\end{proposition}
\begin{proof}
We use the notation of the proof of Theorem~\ref{thm:range}(d); in particular, $\kappa$ and $\theta$ belong to $\alpha$ and $h$.

\emph{A concave function.} Let $F(a',b')$ be the maximum of $d-\lambda r$ on the section at $(a',b')\in\mathcal Q$, and $J(b')=F(\frac14-b',b')$. By Theorem~\ref{thm:range}(a), $F$ and $J$ are concave. For fixed $h$ the inequality \eqref{eq:upper} holds for all $b'\in(0,\frac3{16})$, with equality for $b'=\frac34h(1-h)$. Hence $-(4\theta+2)$ is a supergradient of $J$ at this point. As $\theta$ depends continuously on $h$, this is a continuous choice of supergradients of a concave function. Therefore, $J$ is differentiable, and $J'(b)=-(4\theta+2)$. Moreover, the construction in the proof of Theorem~\ref{thm:range}(e) shows that
\begin{equation}\label{eq:Flow}
F(a',b')\ge\ell(a',b'):=J(b')-\bigl(\tfrac14-a'-b'\bigr)\qquad\text{for }b'\le3a' .
\end{equation}

\emph{The supergradient.} Suppose that the assertion is false. Then we have equality in \eqref{eq:Flow} at $(a,b)$. Since $(a,b)$ is an interior point of $\mathcal Q$ with $b<3a$, the concave function $F$ has a supergradient $q\in\R^2$ there, and the function
\[
(a',b')\longmapsto F(a,b)+\bigl\langle q,(a'-a,b'-b)\bigr\rangle-\ell(a',b')
\]
is non-negative in a neighbourhood of $(a,b)$ and vanishes at $(a,b)$. As it is differentiable, its gradient vanishes there, and we obtain
\[
q=\nabla\ell(a,b)=\bigl(1,J'(b)+1\bigr)=\bigl(1,-(4\theta+1)\bigr).
\]
This means that $F(a',b')\le F(a,b)+(a'-a)-(4\theta+1)(b'-b)$ for all $(a',b')\in\mathcal Q$. In other words,
\[
L=\xi_\dir-\lambda\,\xi_\fb-\xi_\vol+(4\theta+1)\,\xi_\lev
\]
attains its maximum over all copulas at $(a,b,d_\alpha-(\frac14-a-b),r_\alpha)$. The distribution $\mu$ of pairs $(P_+,P_-)$ in the conclusion of the proof of Theorem~\ref{thm:range}(d) yields the same value of $L$, so it maximizes $L$ as well. By \eqref{eq:r1},
\[
L=\tfrac12+\tfrac32\iint\bigl[\theta(G_+-G_-)^2-\kappa(H_++H_-)^2-H_+H_--(1-G_+)(1-G_-)\bigr]dm\,dt .
\]
\emph{The modification.} We now increase $L$ by modifying $\mu$. Let $\delta>0$ be small and $h-2\delta<x<h-\delta$, so that $h-\delta<x+\delta<h$. We write $w=w_\alpha(x)$, $w'=w_\alpha(x+\delta)$ and $w_h=\frac1\alpha\frac h{1-h}\in(\alpha,1)$, so $w,w'\to w_h$ as $\delta\to0$. Let $0<p<\alpha$ be fixed. In the pair belonging to $x$ we move a part of mass $p$ of the conditional law of $M'$ for $U<\frac12$ from $1-x$ to $1-x-\delta$, and we choose $V<\frac12$ on this part. This is possible, because the remaining part of mass $1-p$ carries the balance $-(w-p)$, where $0<w-p\le1-p$. In the pair belonging to $x+\delta$ we replace $t_-=1-x-\delta$ by $1-x$ with probability $p$, and keep $s_\pm$. Thus a mass $p$ is moved from $1-x$ to $1-x-\delta$ in the first pair, and the same mass is moved from $1-x-\delta$ to $1-x$ in the second one. Since $x$ and $x+\delta$ occur with the same density, the mean of the laws $P_\pm$ does not change, and \eqref{eq:unif} still holds.

\emph{The gain.} The integrand changes only for $t\in(1-x-\delta,1-x)$, where $G_+=1$ and $H_+=0$. In the first case $(1-G_-,-H_-)$ changes from $(1,w)$ to $(1-p,w-p)$, and in the second case, with probability $p$, from $(0,0)$ to $(1,w')$. Hence the sum of both integrals over $t$ changes by $\delta$ times
\[
\theta\bigl((1-p)^2-1\bigr)-\kappa\bigl((w-p)^2-w^2\bigr)+p\,(\theta-\kappa w'^2)\ \longrightarrow\ p\,\bigl(\kappa w_h(2-w_h)-\theta\bigr)-(\kappa-\theta)\,p^2 ,
\]
as $\delta\to0$. The convergence is uniform in $x\in(h-2\delta,h-\delta)$, because the left-hand side depends on $x$ only through the values $w,w'$ of the function $w_\alpha$ at two points of $(h-2\delta,h)$, and $w_\alpha$ is continuous near $h$ with $w_\alpha(h)=w_h$. We denote the limit by $c_p$. From $\theta=\frac{\alpha w_h-\kappa(w_h^2-\alpha w_h)}{1-\alpha w_h}$ and $\kappa=\frac\alpha{2(1-\alpha)}$ we obtain
\[
\kappa w_h(2-w_h)-\theta=\frac{\alpha^2w_h(1-w_h)^2}{2(1-\alpha)(1-\alpha w_h)}>0 .
\]
Hence $c_p>0$ if $p$ is sufficiently small, and we fix such a $p$. As $x$ has the density $2$ with respect to $\mu$, the modification changes $L$ by
\[
\tfrac32\int_{h-2\delta}^{h-\delta}2\,\delta\,\bigl(c_p+o(1)\bigr)dx=3\,\delta^2\bigl(c_p+o(1)\bigr),
\]
which is positive for small $\delta$. This contradicts the maximality of $L$.
\end{proof}

\section{Volatility models}\label{sec:volmod}

\subsection{The range for a given innovation law}

The results of the preceding sections do not require any model. In financial econometrics, however, one usually starts with the assumption that a return is the product of a volatility and an unpredictable innovation,
\[
Y=\sigma\,\varepsilon,
\]
where $\sigma>0$ may depend on the past, and $\varepsilon$ is symmetric and independent of the past. ARCH, GARCH and stochastic volatility models are of this form. By Proposition~\ref{prop:garch}, such a model has neither direction nor feedback. It is described by the pair $(\xi_\vol,\xi_\lev)$ alone, and we know from Theorem~\ref{thm:range} that this pair lies in the quadrilateral $\mathcal Q$. It remains to determine which part of $\mathcal Q$ can be attained by volatility models.

At first sight, one might expect this to be only a small part of $\mathcal Q$, for three reasons. First, for many of the extremal copulas in Section~\ref{sec:range} the later magnitude is a function of $X$. In a volatility model with, say, Gaussian innovations this is impossible, since $|Y|=\sigma|\varepsilon|$ is still random if $\sigma$ is known exactly, and it can be arbitrarily small however large $\sigma$ is. Second, in practice one expects that $\sigma$ increases with $|X|$ and that it is larger after a loss than after a gain, and it is not obvious whether this is compatible with extreme values of $\xi_\vol$ and $\xi_\lev$. Third, the values for the ARCH processes in Table~\ref{tab:ex} are smaller than the bounds by more than an order of magnitude.

The following theorem shows that this expectation is wrong as long as the law of $\sigma$ is not restricted. Neither the noise nor the monotonicity excludes more than two edges of $\mathcal Q$.

\begin{theorem}\label{thm:volmod}
Let $\varepsilon$ be symmetric with $\Pp(\varepsilon=0)=0$. Consider the set $\mathcal M$ of all pairs $(X,Y)$ with continuous laws and $Y=\sigma\varepsilon$, where $\sigma>0$ and $\varepsilon$ is independent of $(X,\sigma)$.
\begin{enumerate}
\item[(a)] If $|\varepsilon|$ is constant, then
\[
\bigl\{(\xi_\vol,\xi_\lev):(X,Y)\in\mathcal M\bigr\}=\mathcal Q .
\]
\item[(b)] If $|\varepsilon|$ is not constant, and $|\varepsilon|$ or $1/|\varepsilon|$ is unbounded, e.g.\ for Gaussian or Student innovations, then
\[
\bigl\{(\xi_\vol,\xi_\lev):(X,Y)\in\mathcal M\bigr\}=\mathcal Q^*:=\bigl\{(a,b):\ a,b\ge0,\ a+b<\tfrac14,\ b<a+\tfrac18\bigr\}.
\]
\item[(c)] If $|\varepsilon|$ is not constant, and both $|\varepsilon|$ and $1/|\varepsilon|$ are bounded, then
\[
\bigl\{(\xi_\vol,\xi_\lev):(X,Y)\in\mathcal M\bigr\}=\bigl\{(a,b):\ a,b\ge0,\ a+b<\tfrac14,\ b\le a+\tfrac18\bigr\}.
\]
\end{enumerate}
All three statements remain true if we only admit models with symmetric $X$ for which the conditional law of $\sigma$ given $X=x$ is stochastically increasing in $|x|$ on both half-lines, and stochastically larger for $X=-x$ than for $X=x$, $x>0$.
\end{theorem}
Thus, for a fixed innovation law, the whole quadrilateral is attained except for at most the two edges of $\mathcal Q$ which do not contain $0$. By Remark~\ref{rem:stationary}, the same is true for stationary models.
\begin{proof}
\emph{Edges.} We may assume that $X$ is uniform on $(-1,1)$, so $|X|=M$. First we construct variables $R\in(0,1)$, uniformly distributed and with a monotone dependence on $X$ as in the theorem, such that the pairs belonging to $M'=R$ run through the two edges. For the edge from $(0,\frac18)$ to $(\frac1{16},\frac3{16})$ let $p\in[0,1]$, let $\tilde M$ be equal to $M$ with probability $p$ and otherwise uniform and independent, and
\[
R=\tfrac12\tilde M\ \text{ if }X>0,\qquad R=\tfrac12+\tfrac12\tilde M\ \text{ if }X<0 .
\]
As in the proof of Theorem~\ref{thm:range}(b), $\xi_\lev=\frac18+\xi_\vol$, and $\xi_\vol=\frac{p^2}{16}$, because $\bar G-t$ is $p$ times the corresponding function for \eqref{eq:corner}. For the edge from $(\frac1{16},\frac3{16})$ to $(\frac14,0)$ let $c\in[0,1]$, $R=M$ if $M\le c$, and for $M>c$
\[
R=c+\tfrac12(M-c)\ \text{ if }X>0,\qquad R=\tfrac{1+c}2+\tfrac12(M-c)\ \text{ if }X<0 .
\]
Then $R$ is a function of $X$, so $\xi_\vol+\xi_\lev=\frac14$. Here $\int_0^1G_+G_-dm$ equals $t$ for $t\le c$, $c$ for $c\le t\le\frac{1+c}2$, and $2t-1$ for $t\ge\frac{1+c}2$, which gives $\xi_\vol=\frac1{16}(1+6c-3c^2)$ and $\xi_\lev=\frac3{16}(1-c)^2$. The two families together form a path $(R_s)_{0\le s\le1}$ whose functions $G_\pm^s$ depend continuously on $s$ in $L^2((0,1)^2)$. In all cases $R_s$ is stochastically increasing in $|X|$ on both sides, and larger for $X<0$.

\emph{Star-shape.} If $\sigma$ is replaced by an independent copy with probability $1-p$, then $C-\Pi$ is multiplied by $p$, and both parts by $p^2$. This preserves the conditions on $\sigma$.

\emph{(a)} We may assume $|\varepsilon|=1$, so $|Y|=\sigma$. With $\sigma=R_s$ and the star-shape we obtain all of $\mathcal Q$.

\emph{(b)} \emph{Inclusion.} If $\xi_\vol+\xi_\lev=\frac14$, then $|Y|=\sigma|\varepsilon|$ is a function of $X$. As $|\varepsilon|$ is independent of $(X,\sigma)$, it would have to be constant. If $\xi_\lev=\frac18+\xi_\vol$, then the proof of Theorem~\ref{thm:range}(b) shows that $|\Delta|=\bar G$ for almost all $(m,t)$ with $t<\frac12$ and $|\Delta|=1-\bar G$ for almost all $(m,t)$ with $t>\frac12$. Hence one of the functions $G_\pm$ vanishes in the first case, and one of them equals $1$ in the second case. If $1/|\varepsilon|$ is unbounded, then $\Pp(\sigma|\varepsilon|\le y\,|X)>0$ for all $y>0$, which contradicts the first statement. If $|\varepsilon|$ is unbounded, then $\Pp(\sigma|\varepsilon|\le y\,|X)<1$ for all $y>0$, which contradicts the second one.

\emph{Attainment.} Let $n\in\mathbb N$ and $\sigma=e^{nR_s}$. Then the rank of $|Y|$ is that of $W=R_s+\frac1n\log|\varepsilon|$. The distribution function $F_n$ of $W$ does not depend on $s$, and it has a density $f_n(x)=\Pp(0<x-\frac1n\log|\varepsilon|<1)\le1$. The conditional distribution functions of $W$ are
\[
F_\pm^s(m,x)=\E\bigl[G_\pm^s\bigl(m,x-\tfrac1n\log|\varepsilon|\bigr)\bigr],
\]
where $G_\pm^s(m,\cdot)$ is extended by $0$ and $1$. Let $(a_n(s),b_n(s))$ be the pair $(\xi_\vol,\xi_\lev)$ of the model, so
\[
a_n(s)=\tfrac32\int_\R\int_0^1\bigl(\tfrac12(F_+^s+F_-^s)-F_n(x)\bigr)^2dm\,f_n(x)\,dx,\quad b_n(s)=\tfrac38\int_\R\int_0^1(F_+^s-F_-^s)^2dm\,f_n(x)\,dx .
\]
Both are continuous in $s$. Let $(a(s),b(s))$ be the corresponding pair for $M'=R_s$, which runs through the two edges. We show that
\begin{equation}\label{eq:unifconv}
\sup_{0\le s\le1}|a_n(s)-a(s)|\to0,\qquad\sup_{0\le s\le1}|b_n(s)-b(s)|\to0\qquad(n\to\infty).
\end{equation}
Put
\[
\delta_n=\int_0^1\bigl(1-f_n(x)\bigr)dx,\qquad\omega_n=\sup_{0\le s\le1}\max_\pm\int_0^1\!\!\int_0^1|F_\pm^s-G_\pm^s|\,dm\,dx .
\]
Since $f_n\to1$ almost everywhere on $(0,1)$, we have $\delta_n\to0$ by dominated convergence, and $\delta_n$ is also the mass of $f_n$ outside $(0,1)$. In order to show that $\omega_n\to0$, let
\[
\omega(y)=\sup_{0\le s\le1}\max_\pm\int_0^1\!\!\int_0^1\bigl|G_\pm^s(m,x-y)-G_\pm^s(m,x)\bigr|\,dm\,dx,\qquad y\in\R .
\]
The functions $G_\pm^s$ form a compact set in $L^2((0,1)^2)$, on which small translations are uniformly close to the identity. Hence $\omega(y)\to0$ as $y\to0$. As $\omega\le1$ and $\frac1n\log|\varepsilon|\to0$ almost surely, we obtain $\omega_n\le\E[\omega(\frac1n\log|\varepsilon|)]\to0$.

We now compare the integrals. Let $A_n=\frac12(F_+^s+F_-^s)$ and $A=\frac12(G_+^s+G_-^s)$. For $x\in(0,1)$ all functions take values in $[0,1]$, so that
\[
\bigl|(A_n-F_n)^2f_n-(A-x)^2\bigr|\le(1-f_n)+2\,|A_n-A|+2\,|F_n-x| .
\]
Since $F_n(x)=\int_0^1A_n\,dm$ and $x=\int_0^1A\,dm$, the integral of $|F_n-x|$ is at most $\omega_n$ as well. For $x\notin(0,1)$ the integrand of $a_n(s)$ is at most $f_n$. Altogether,
\[
|a_n(s)-a(s)|\le\tfrac32\bigl(2\,\delta_n+4\,\omega_n\bigr),\qquad|b_n(s)-b(s)|\le\tfrac38\bigl(2\,\delta_n+4\,\omega_n\bigr),
\]
where the second estimate follows in the same way from $|(F_+^s-F_-^s)^2-(G_+^s-G_-^s)^2|\le2\,|F_+^s-G_+^s|+2\,|F_-^s-G_-^s|$. This proves \eqref{eq:unifconv}.

For $s=0$ the functions $G^0_\pm$ do not depend on $m$, so $a_n(0)=0$, and for $s=1$ we have $G_+^1=G_-^1$ and $b_n(1)=0$. Therefore, $(a_n,b_n)$ is a curve from the $\xi_\lev$-axis to the $\xi_\vol$-axis which is uniformly close to the two edges for large $n$. Now let $z\in\mathcal Q^*$, $z\ne0$. By continuity the ray from $0$ through $z$ meets the curve, and for large $n$ the intersection point is close to the edges and therefore lies beyond $z$. By the star-shape, $z$ is attained. The point $z=0$ is attained if $\sigma$ is constant.

\emph{(c)} The first part of the proof of (b) excludes the edge $a+b=\frac14$, and the attainment of $\mathcal Q^*$ did not use that $|\varepsilon|$ or $1/|\varepsilon|$ is unbounded. It remains to realize the points $(a,a+\frac18)$ with $0\le a<\frac1{16}$. Let $\tilde M$ be as above, and put $\sigma=e^{n\tilde M}$ if $X>0$ and $\sigma=\lambda e^{n\tilde M}$ if $X<0$. If $\lambda$ is sufficiently large, then all values of $|Y|$ for $X<0$ are larger than those for $X>0$. Hence $G_-=0$ for $t<\frac12$ and $G_+=1$ for $t>\frac12$, so that $\xi_\lev=\frac18+\xi_\vol$. Moreover, $\xi_\vol=p^2a_n$, where $a_n$ belongs to $p=1$, and $a_n\to\frac1{16}$ as $n\to\infty$ by the same argument as in (b). This yields all $a\in[0,\frac1{16})$.
\end{proof}

\begin{remark}\label{rem:stationary}
Every pair in Theorem~\ref{thm:volmod} also occurs in a stationary model. Given $(X,Y)$ as in the theorem with copula $C$, consider the stationary Markov chain $X_{t+1}=\sigma_{t+1}\varepsilon_{t+1}$ whose marginal law is that of $Y$ and in which $\sigma_{t+1}$ is drawn from the conditional law of $\sigma$ given that $X$ has the same rank as $X_t$. The copula of $(X_t,X_{t+1})$ is $C$. In general, however, this chain is not an ARCH or GARCH process.
\end{remark}

\subsection{The influence of the law of the volatility}

Theorem~\ref{thm:volmod} does not explain why the values for the ARCH processes in Table~\ref{tab:ex} are so small. The reason is the following bound, which holds no matter how $\sigma$ depends on $X$.

\begin{proposition}\label{prop:ceiling}
Let $Y=\sigma\varepsilon$ be a volatility model as in Theorem~\ref{thm:volmod}.
\begin{enumerate}
\item[(a)] We have
\begin{equation}\label{eq:ceiling}
\xi_\vol+\xi_\lev\le\tfrac14\,\xi(M'|\sigma),
\end{equation}
with equality if $\sigma$ is a function of $X$. The right-hand side depends only on the laws of $\sigma$ and $\varepsilon$.
\item[(b)] If $\varepsilon$ is Gaussian, then
\begin{equation}\label{eq:arcsin}
\tfrac14\,\xi(M'|\sigma)=\frac3\pi\,\E\Bigl[\arcsin\frac{\tilde\sigma^2}{\sigma^2+\tilde\sigma^2}\Bigr]-\frac12 ,
\end{equation}
where $\tilde\sigma$ is an independent copy of $\sigma$.
\end{enumerate}
\end{proposition}
\begin{proof}
(a) As $\varepsilon$ is independent of $(X,\sigma)$, we have
\[
\Pp(M'\le t\,|X)=\E\bigl[\Pp(M'\le t\,|\sigma)\,\big|\,X\bigr],
\]
and Jensen's inequality yields $\E[(\Pp(M'\le t|X)-t)^2]\le\E[(\Pp(M'\le t|\sigma)-t)^2]$. Integration over $t$ and Theorem~\ref{thm:mag} give \eqref{eq:ceiling}. If $\sigma$ is a function of $X$, then $\Pp(M'\le t|X)=\Pp(M'\le t|\sigma)$, and we have equality.

(b) Let $\varepsilon_1,\varepsilon_2,\varepsilon_3$ be independent copies of $\varepsilon$ which are independent of $\sigma$ and $\tilde\sigma$. Since $\tilde\sigma|\varepsilon_3|$ is an independent copy of $|Y|$,
\[
\tfrac14\,\xi(M'|\sigma)=\tfrac32\,\Pp\bigl(\sigma|\varepsilon_1|\le\tilde\sigma|\varepsilon_3|,\ \sigma|\varepsilon_2|\le\tilde\sigma|\varepsilon_3|\bigr)-\tfrac12 .
\]
Given $s=\tilde\sigma/\sigma$, this is the probability that a standard normal vector in $\R^3$ lies in the double pyramid $\{|x_1|,|x_2|\le s|x_3|\}$. Each of its two halves has the solid angle $4\arcsin\frac{s^2}{1+s^2}$, so the probability equals $\frac2\pi\arcsin\frac{s^2}{1+s^2}$.
\end{proof}

The expression \eqref{eq:arcsin} vanishes if $\sigma$ is constant, and it is close to $\frac14$ only if the quotient of two independent copies of $\sigma$ is typically very large or very small. For instance, if $\sigma$ varies at most by a factor of $2$, then the quotient in \eqref{eq:arcsin} lies in $[\frac15,\frac45]$, and since the arcsine is convex on $[0,1]$, we get
\[
\xi_\vol+\xi_\lev\le\tfrac3{2\pi}\bigl(\arcsin\tfrac15+\arcsin\tfrac45\bigr)-\tfrac12\approx0.039 .
\]
Financial returns are often described by a Student distribution. If $Y$ has a Student distribution with $k$ degrees of freedom and $\varepsilon$ is Gaussian, then $\sigma^{-2}$ has a gamma distribution, and the quotient in \eqref{eq:arcsin} has the beta distribution with both parameters equal to $\frac k2$. This yields
\begin{equation}\label{eq:student}
\xi_\vol+\xi_\lev\le\tfrac4\pi-\tfrac54\approx0.0232\quad(k=4),\qquad\xi_\vol+\xi_\lev\le\tfrac{5664}{35\pi}-\tfrac{103}2\approx0.0116\quad(k=8).
\end{equation}
For the two ARCH processes in Table~\ref{tab:ex} the volatility is a function of the previous value. Therefore, we have equality in \eqref{eq:ceiling}, and no other dependence of $\sigma$ on $X$ with the same law of $\sigma$ would lead to a larger value of $\xi$. Consequently, the volatility and the leverage part of financial returns should be compared with \eqref{eq:ceiling} rather than with $\frac14$.

\section{Conclusion}\label{sec:concl}

In this article we decomposed the coefficient $\xi$ into four orthogonal parts,
\[
\xi=\xi_\dir+\xi_\vol+\xi_\lev+\xi_\fb ,
\]
which measure the influence of the sign and the magnitude of $X$ on the sign and the magnitude of $Y$. The decomposition does not require any model and follows from the symmetries of the unit square alone. It shows, in particular, that Spearman's $\rho$ and Blomqvist's $\beta$ depend only on one of the four parts, and we determined the exact regions which describe this relation.

The exact range of the four parts provides the scale on which they have to be read. For instance, a leverage part above $\frac18$ is impossible without volatility clustering, and the predictability of the later magnitude contributes at most $\frac14$ to $\xi$. Volatility models attain the whole quadrilateral $\mathcal Q$ except for at most two edges. In particular, every interior point of $\mathcal Q$ is attained for every law of the innovation. For a given law of the volatility, however, the attainable values may be considerably smaller, and Proposition~\ref{prop:ceiling} yields the appropriate bound. In applications, the four parts thus indicate which kinds of dependence a suitable model has to reproduce, and whether it uses the full strength which the law of its volatility allows.

\section*{Declaration of generative AI and AI-assisted technologies in the manuscript preparation process}

During the preparation of this work, the author used Claude (Anthropic) for symbolic and numerical computations, for literature search, and for editing and revising the text. After using this tool, the author reviewed and edited the content as needed and takes full responsibility for the content of the published article.


\begin{thebibliography}{99}

\bibitem[Anatolyev and Gospodinov(2010)]{AnatolyevGospodinov2010}
S.~Anatolyev, N.~Gospodinov, Modeling financial return dynamics via decomposition, J. Bus. Econom. Statist. 28 (2010) 232--245.

\bibitem[Ansari and Rockel(2026)]{AnsariRockel2026}
J.~Ansari, M.~Rockel, The exact region and an inequality between Chatterjee's and Spearman's rank correlations, J. Multivariate Anal. 214 (2026) 105630.

\bibitem[Bekaert and Wu(2000)]{BekaertWu2000}
G.~Bekaert, G.~Wu, Asymmetric volatility and risk in equity markets, Rev. Financ. Stud. 13 (2000) 1--42.

\bibitem[Bladt and McNeil(2022)]{BladtMcNeil2022}
M.~Bladt, A.J.~McNeil, Time series copula models using d-vines and v-transforms, Econometrics and Statistics 24 (2022) 27--48.

\bibitem[Chatterjee(2021)]{Chatterjee2021}
S.~Chatterjee, A new coefficient of correlation, J. Amer. Statist. Assoc. 116 (2021) 2009--2022.

\bibitem[Chicheportiche and Bouchaud(2011)]{ChicheporticheBouchaud2011}
R.~Chicheportiche, J.-P.~Bouchaud, Goodness-of-fit tests with dependent observations, J. Stat. Mech. (2011) P09003.

\bibitem[Dette et~al.(2013)]{DetteSiburgStoimenov2013}
H.~Dette, K.F.~Siburg, P.A.~Stoimenov, A copula-based non-parametric measure of regression dependence, Scand. J. Stat. 40 (2013) 21--41.

\bibitem[Dias et~al.(2027)]{DiasHanMcNeil2027}
A.~Dias, J.~Han, A.J.~McNeil, GARCH copulas, v-transforms and D-vines for stochastic volatility, J. Multivariate Anal. 217 (2027) 105695.

\bibitem[Fuchs(2026)]{Fuchs2026}
S.~Fuchs, Chatterjee's rank correlation under Student-$t$ dependence, preprint, arXiv:2611.37266, 2026.

\bibitem[Fuchs et~al.(2026)]{FuchsLimbachSchuerrer2026}
S.~Fuchs, C.~Limbach, F.~Sch\"urrer, On exact regions between measures of concordance and Chatterjee's rank correlation for lower semilinear copulas, Int. J. Approx. Reason. 189 (2026) 109588.

\bibitem[Genest et~al.(2023)]{GenestHronNeslehova2023}
C.~Genest, K.~Hron, J.G.~Ne\v{s}lehov\'a, Orthogonal decomposition of multivariate densities in Bayes spaces and relation with their copula-based representation, J. Multivariate Anal. 198 (2023) 105228.

\bibitem[Glosten et~al.(1993)]{GlostenJagannathanRunkle1993}
L.R.~Glosten, R.~Jagannathan, D.E.~Runkle, On the relation between the expected value and the volatility of the nominal excess return on stocks, J. Finance 48 (1993) 1779--1801.

\bibitem[Hofert and Pang(2026)]{HofertPang2026}
M.~Hofert, Z.~Pang, W-transforms: uniformity-preserving transformations and induced dependence structures, Electron. J. Stat. 20 (2026) 3460--3500.

\bibitem[Loaiza-Maya et~al.(2018)]{LoaizaMayaSmithManeesoonthorn2018}
R.~Loaiza-Maya, M.S.~Smith, W.~Maneesoonthorn, Time series copulas for heteroskedastic data, J. Appl. Econometrics 33 (2018) 332--354.

\bibitem[Mandelbrot(1963)]{Mandelbrot1963}
B.~Mandelbrot, The variation of certain speculative prices, J. Business 36 (1963) 394--419.

\bibitem[McNeil(2021)]{McNeil2021}
A.J.~McNeil, Modelling volatile time series with v-transforms and copulas, Risks 9 (2021) 14.

\bibitem[McNeil et~al.(2025)]{McNeilNeslehovaSmith2025}
A.J.~McNeil, J.G.~Ne\v{s}lehov\'a, A.D.~Smith, Measures and models of non-monotonic dependence, preprint, arXiv:2512.10828, 2025.

\bibitem[Orenday Lares and Rockel(2026)]{OrendayLaresRockel2026}
J.I.~Orenday Lares, M.~Rockel, The exact region between Chatterjee's $\xi$ and Blomqvist's $\beta$, preprint, arXiv:2606.30033, 2026.

\bibitem[Rockel(2026a)]{Rockel2026footrule}
M.~Rockel, On the exact region between Chatterjee's rank correlation and Spearman's footrule, J. Comput. Appl. Math. 485 (2026) 117466.

\bibitem[Rockel(2026b)]{Rockel2026blest}
M.~Rockel, The exact region between Chatterjee's and Blest's rank correlations, Int. J. Approx. Reason. 197 (2026) 109744.

\bibitem[Siburg(2026)]{Siburg2026}
K.F.~Siburg, The monotone part of Chatterjee's rank correlation, preprint, arXiv:2610.35340, 2026.

\bibitem[Siburg and Stoimenov(2008)]{SiburgStoimenov2008}
K.F.~Siburg, P.A.~Stoimenov, A scalar product for copulas, J. Math. Anal. Appl. 344 (2008) 429--439.

\end{thebibliography}
\end{document}